\documentclass[11pt,reqno]{amsart}
\usepackage[T1]{fontenc}
\usepackage{amsmath,amssymb,amsthm}
\usepackage{mathpazo}
\usepackage[a4paper,top=26mm,bottom=26mm,left=30mm,right=30mm]{geometry}
\usepackage{microtype}
\usepackage{amsthm}
\usepackage[shortlabels]{enumitem}
\usepackage[hidelinks,bookmarksnumbered]{hyperref}
\newcommand{\Q}{\mathbb Q}
\newcommand{\Z}{\mathbb Z}
\newcommand{\F}{\mathbb F}
\newtheoremstyle{plainx}{\medskipamount}{\medskipamount}{\itshape}{}{\bfseries}{.}{.5em}{\thmnote{#3}}
\newtheoremstyle{remx}{\medskipamount}{\medskipamount}{\normalfont}{}{\bfseries}{.}{.5em}{\thmnote{#3}}
\theoremstyle{plainx}\newtheorem*{thmx}{Theorem}
\theoremstyle{remx}
\theoremstyle{plain}
\newcommand{\Qbar}{\overline{\Q}}
\DeclareMathOperator{\Gal}{Gal}
\DeclareMathOperator{\Ram}{Ram}
\DeclareMathOperator{\lcm}{lcm}
\newtheorem*{thmA}{Theorem A}
\newtheorem*{thmB}{Theorem B}
\newtheorem{theorem}{Theorem}
\newtheorem{question}{Question}
\newtheorem{proposition}{Proposition}[section]
\newtheorem{corollary}{Corollary}

\newtheorem{lemma}{Lemma}[section]
\numberwithin{equation}{section}
\title[On the Northcott property for infinite nonabelian extensions]{On the Northcott property for infinite nonabelian extensions}
\author[S.Kala]{Sushant Kala}
\address[]{Research Institute of Mathematics, Seoul National University, 1 Gwanak-ro, Gwanak-gu, Seoul 08826, South Korea}
\email{sushantkala786@gmail.com, sushant@snu.ac.kr}

\date{}
\hypersetup{pdftitle={Northcott property for solvable extensions},pdfsubject={Northcott property for solvable extensions}}
\begin{document}
\begin{abstract}
A set of algebraic numbers has the Northcott property if it contains only finitely many elements of bounded absolute Weil height. For a number field $K$, let $K^{(d)}$ be the compositum of all extensions of $K$ of degree at most $d$. Bombieri and Zannier proved that the maximal abelian subextension of $K^{(d)}$ has the Northcott property and asked whether $K^{(d)}$ itself has it. This question remains open for every $d\ge3$, even for $K=\Q$. In this paper, we show that for Galois extensions of a number field whose Galois group has finite exponent, the Northcott property depends only on ramification. This gives a criterion for every field with uniformly bounded local degrees, such as $K^{(d)}$. This allows us to construct nonabelian extensions contained in $\Q^{(3)}$ and $\Q^{(4)}$ that have the Northcott property. Finally, we give a new approach to the question of Bombieri and Zannier, which reduces it to finding, for each $d$, a single field with the Northcott property that generates $K^{(d)}$ together with its maximal abelian subextension. We find such a field for $d=3$ and every number field $K$.
\end{abstract}
% A set of algebraic numbers has the Northcott property if it contains only finitely many elements of bounded absolute Weil height. In 2001, Bombieri and Zannier proved that the maximal abelian subextension of $\Q^{(d)}$, the compositum of all number fields of degree at most $d$, has the Northcott property, and asked whether $\Q^{(d)}$ itself has this property. This question remains open for $d\geq 3$. In this paper, we show that for Galois extensions of a number field whose Galois group has finite exponent the Northcott property is equivalent to a condition on ramification alone. Consequently, it gives an equivalent criterion for property (N) for every field with uniformly bounded local degree, a class that includes $\Q^{(d)}$ for all $d\geq 2$. Moreover, we further simplify this criterion for \(d=3\) and construct new infinite nonabelian extensions of $\Q$ contained in $\Q^{(3)}$ that satisfy the Northcott property. Finally, we show that for every number field $K$, the compositum $K^{(3)}$ of all extensions of $K$ of degree at most $3$ is the compositum of its maximal abelian subextension and a field with the Northcott property, and that such a decomposition exists in every degree $d$ if and only if every $K^{(d)}$ has the Northcott property.
\maketitle

\section{Introduction}\label{sec:intro}

Throughout this paper, $\Qbar$ denotes the algebraic closure of $\Q$ in $\mathbb{C}$ and every algebraic extension of $\Q$ is assumed to lie in $\Qbar$. Denote by $h$ the absolute logarithmic Weil height on $\Qbar$. The Weil height measures the arithmetic complexity of an algebraic number and plays a crucial role in proving finiteness results in Diophantine geometry. A classical theorem of Northcott \cite{Northcott} states that there are only finitely many algebraic numbers of bounded height and bounded degree. \\
 
 In 2001, Bombieri and Zannier \cite{BZ} extended this notion of finiteness to subsets of algebraic numbers of unbounded degree by introducing the Northcott property. More precisely, a subset $S \subseteq \overline{\Q}$ is said to have the \textit{Northcott property (N)} if for every real number $T > 0$, the set 
$$
S(T) = \{\alpha \in S \ | \ h(\alpha) \leq T \}
$$

\noindent
is finite. Northcott's theorem implies that every number field has property (N), and therefore it is natural to ask which infinite algebraic extensions of $\Q$ have it. It is easy to see that not every infinite algebraic extension of $\Q$ has property (N), since algebraic numbers of large degree may have small height. For example, the field $\Q(2^{1/n}:n \geq 2)$ does not have property (N), since $h(2^{1/n}) = (\log 2)/n$ tends to zero as $n \rightarrow \infty$.\\

Let $K$ be a number field and let $d \geq 2$ be an integer. Denote by $K^{(d)}$ the compositum of all extensions of $K$ of degree at most $d$, and by $K_{\rm ab}^{(d)}$ the maximal abelian extension of $K$ contained in $K^{(d)}$. In the same paper \cite[Theorem 1]{BZ}, Bombieri and Zannier established property (N) for $K_{\rm ab}^{(d)}$, thus giving the first examples of infinite extensions with property (N). Since every quadratic extension is Galois and abelian, their theorem implies property (N) for $K^{(2)}$. They further raised the question whether $K^{(d)}$ has property (N) for $d \geq 3$. This question is wide open and the answer is not known even in the simplest case $K=\Q$, $d=3$.\\

Apart from the fields $K_{\rm ab}^{(d)}$, few infinite extensions are known to have property (N). Bombieri and Zannier \cite[Theorem~2]{BZ} gave a sufficient condition for property (N) for infinite Galois extensions in terms of the divergence of a certain sum over the primes at which the extension has finite local degree (see Theorem A in Section 2). Another sufficient condition is due to Widmer \cite[Theorem~3]{Widmer11} and is based on the growth of relative discriminants along a tower of number fields; it was later refined in \cite{Widmer} (see Theorem B in Section 2). In a recent work, Man, Technau, Widmer and Yatsyna \cite{MTWY} expressed $\Q^{(3)}$ as the compositum of $\Q^{(2)}$ and a sequence of cubic fields and established property (N) for the ring generated by the rings of integers of $\Q^{(2)}$ and of these cubic fields. However, passing to the fraction field introduces arbitrary quotients, whose heights are much harder to control.\\

The aim of this paper is to study property (N) for Galois extensions of $K$ of finite exponent, a family that contains $K^{(d)}$ for every $d$. We say that a Galois extension $L/K$, possibly infinite, has \emph{exponent} dividing $m$ if $\sigma^m=1$ for every element $\sigma$ of $\Gal(L/K)$. For instance, the Galois group of every finite Galois subextension of $K^{(d)}/K$ is a subquotient of $S_d^{\,n}$ for some $n$. Hence $K^{(d)}/K$ has exponent dividing $\lcm(1,\dots,d)$.\\

In this paper, we provide an equivalent criterion for property (N) for Galois extensions of finite exponent. For a subset $S \subseteq \Qbar$ and $T > 0$, define
\begin{equation*}\label{eq:Ram}
   \Ram_K(S,T) := \bigcup_{\alpha \in S(T)}
  \bigl\{\, p \text{ prime} : K(\alpha)/K \text{ is ramified at some } v \in M_K \text{ lying above }p\bigr\},
\end{equation*}
where $M_K$ denotes the set of places of $K$. In other words,
$\Ram_K(S,T)$ consists of rational primes $p$ for which some prime of $K$ above $p$ ramifies in $K(\alpha)/K$ for at least one $\alpha\in S$ with $h(\alpha) \leq T$. If $S$ has property (N), then  $\Ram_K(S,T)$ is finite for every $T > 0$, even if the elements of $S$ generate an extension of $K$ ramified at infinitely many primes. Our first result is that the converse holds for Galois extensions of finite exponent.\\

\begin{theorem}\label{Main 2}
Let $F/K$ be a Galois extension of finite exponent. For every subset $S\subseteq F$,
\[
 S\text{ has property (N)}
 \quad\Longleftrightarrow\quad
 \Ram_K(S,T)\text{ is finite for every }T>0.
\]
\end{theorem}

\medskip
Bombieri and Zannier \cite[Proposition 1]{BZ} showed that $K^{(d)}$ has uniformly bounded local degrees, that is, the local degrees $[K^{(d)}_w:\Q_p]$, with $p$ prime and $w$ a place of $K^{(d)}$ above $p$, are bounded independently of $p$ and $w$. Right after it, they asked whether every field with uniformly bounded local degrees has property (N). By a theorem of Checcoli \cite[Theorem 1.2]{Checcoli13}, a Galois extension of a number field has uniformly bounded local degrees if and only if it has finite exponent, so Theorem 1 applies precisely to the Galois extensions with uniformly bounded local degrees. As an immediate consequence of Theorem \ref{Main 2}, we obtain the following corollary.

\begin{corollary}\label{Q^3}
    Let $F\subseteq\Qbar$ be a field with uniformly bounded local degrees. Then $F$ has property (N) if and only if $\Ram_\Q(F,T)$ is finite for every $T>0$. In particular, for every number field $K$ and every $d\ge2$, the field $K^{(d)}$ has property (N) if and only if $\Ram_K(K^{(d)},T)$ is finite for every $T>0$.\\
\end{corollary}

Our second result is a relative version of Theorem~\ref{Main 2}. It shows that, in the criterion of Theorem~\ref{Main 2}, the primes that ramify in a fixed Galois extension $L/\Q$ with property (N) can be ignored. For a field $F\subseteq\Qbar$, let $\Ram(F)$ denote the set of rational primes that ramify in some number field contained in $F$.\\

\begin{thmx}[Theorem \ref{main-2'}']\label{main-2'}
Let $L/\Q$ be a Galois extension with property (N), and let $F/\Q$ be a Galois extension of finite exponent such that $\Ram(L)\cap\Ram(F)$ is finite. Then a subset $S\subseteq LF$ has property (N) if and only if $\Ram_\Q(S,T)\setminus\Ram(L)$ is finite for every $T>0$.\\
\end{thmx}

For $L=\Q$, Theorem 1$'$ gives Theorem 1 with $K=\Q$. Combined with a local height bound, it leads to the following proposition, in which $\zeta_m$ denotes a primitive $m$-th root of unity.\\

\begin{proposition}\label{cor'}
Let $L/\Q$ be a Galois extension with property (N), let $m\ge2$, and let $A$ be a set of nonzero integers such that only finitely many primes that ramify in $L$ divide an element of $A$. Then $L(\zeta_m,\sqrt[m]{a}:a\in A)$ has property (N). \\
\end{proposition}

When $L$ is a number field, the above proposition follows from \cite[Corollary 2]{BZ}. The main point of the proposition is that $L$ may be any infinite Galois extension of $\Q$ with property (N). Taking $A$ to be the set of all primes that are unramified in $L$, we obtain the following corollary.\\ 

\begin{corollary}\label{Cor2}
Let $L/\Q$ be a Galois extension with property (N) and let $m\ge2$. Then the field generated over $L$ by $\zeta_m$ and the $m$-th roots of all primes that are unramified in $L$ has property (N).\\
\end{corollary}

Theorem \ref{Main 2} also gives property (N) for fields generated by nonabelian extensions of $\Q$, provided that their ramification is sufficiently sparse. We illustrate this with dihedral extensions of degree $8$. Let $D_8$ be the dihedral group of order $8$. For a Galois extension $M/\Q$ with $\Gal(M/\Q)\simeq D_8$, let $M^{\rm ab}$ denote its maximal abelian subfield.\\

\begin{proposition}\label{D8}
Let $\mathcal P$ be a set of pairs $\{p,q\}$ of distinct odd primes such that every finite set $S$ of primes contains at most $|S|$ pairs of $\mathcal P$. Let $D_{\mathcal P}$ be the compositum of $\Q^{(2)}$ and all Galois extensions $M/\Q$ with $\Gal(M/\Q)\simeq D_8$ and $M^{\rm ab}=\Q(\sqrt p,\sqrt q)$ for some $\{p,q\}\in{\mathcal P}$. Then the set $\bigcup_{\mathcal P} D_{\mathcal P}$, where ${\mathcal P}$ runs over all such sets, has property (N). In particular, every $D_{\mathcal P}$ has property (N).\\  
\end{proposition}
For instance, let $\mathcal P$ consist of the pairs $\{p,q_p\}$ with $p\equiv5\pmod 8$ prime and $q_p$ the least prime $\equiv1\pmod{8p}$. By the Hasse norm theorem, $q_p=N(a_p)$ for some $a_p\in\Q(\sqrt p)$, e.g.\ $a_5=(13+\sqrt5)/2$. This set satisfies the hypothesis of Proposition \ref{D8} and hence gives an infinite extension satisfying property (N) inside $\Q^{(4)}$.\\

Our next theorem shows that for $K=\Q$, $d=3$ we can go further and reduce the ramification condition to quadratic fields. For $\alpha\in\Q^{(3)}$, let $M_\alpha$ be the Galois closure of $\Q(\alpha)/\Q$ and set $E_\alpha=M_\alpha\cap\Q^{(2)}$. Thus $E_\alpha$ is the field generated by the quadratic subfields of $M_\alpha$. Further, denote by
 $E_T$ the compositum of the fields $E_\alpha$ with $\alpha\in\Q^{(3)} \text{ such that } h(\alpha)\le T$.\\

\begin{theorem}\label{Q3}
The following are equivalent.
\begin{enumerate}[(a)]
\item The field $\Q^{(3)}$ has property (N).
\item For each $T>0$, the field $E_T$ is a number field.
\item For each $T>0$, only finitely many primes $p$ have even ramification index in at least one $M_\alpha/\Q$ with $\alpha\in\Q^{(3)}$ and $h(\alpha)\le T$.\\
\end{enumerate}
\end{theorem} 

In other words, the above theorem says that property (N) for $\Q^{(3)}$ is equivalent to a finiteness statement about quadratic fields and, compared with Corollary \ref{Q^3}, the ramification of order three is automatically controlled by the height once the quadratic subfields are.\\

Our main result in support of the criterion given by Theorem \ref{Main 2} is the following theorem, which shows that $\Q^{(3)}$ contains infinite extensions of $\Q$ with property (N) to which none of the criteria mentioned earlier applies.\\

\begin{samepage}
\begin{theorem}\label{Main 3}
There exist an infinite nonabelian Galois extension $L/\Q$ contained in $\Q^{(3)}$ and an infinite set $R$ of primes such that 
\begin{enumerate}[(a)]
    \item both $L$ and $L'=L(\zeta_3, \sqrt[3]{\ell} : \ell \in R)$ have property (N), and $[L':L]=\infty$,
    \item none of the criteria of Bombieri--Zannier \cite{BZ} and Widmer \cite{Widmer} applies to any Galois extension of $\Q$ containing $L$.\\
\end{enumerate}
\end{theorem}

More precisely, every Galois extension $\tilde L$ of $\Q$ containing $L$ is nonabelian over every number field $K\subseteq\tilde L$, so it is not contained in any $K^{(d)}_{\rm ab}$ and it further satisfies $\frak S(\tilde L)<\infty$, so Theorem A does not apply. Moreover, for every number field $K\subseteq\tilde L$ the hypothesis of Theorem B fails for $\tilde L/K$. \\

Finally, we relate the question of Bombieri and Zannier to the structure of $K^{(d)}$ as a compositum. Since the field $K^{(d)}_{\rm ab}$ has property (N), the difficulty lies entirely in the nonabelian part of $K^{(d)}$. It is known that property (N) is preserved under finite extensions \cite{DZ}. In particular, the compositum of a field with property (N) and a number field again has property (N). This can fail for the compositum of two infinite extensions. For instance, let $\ell_1,\ell_2,\dots$ be distinct primes, let $\zeta_{\ell_n}$ be a primitive $\ell_n$-th root of unity, and choose primes $q_n\nmid\ell_1\cdots\ell_nq_1\cdots q_{n-1}$ such that $(\log q_n)/\ell_n\to\infty$. Then the local height bound of Lemma \ref{prop:inertia-estimate} shows that both $\Q(q_n^{1/\ell_n}:n\ge1)$ and $\Q(\zeta_{\ell_n}q_n^{1/\ell_n}:n\ge1)$ have property (N). However, their compositum contains the infinitely many roots of unity $\zeta_{\ell_n}$, and so it does not have property (N). This leads to the following question.

\medskip
\noindent
\begin{question}\label{Question} 
\emph{Let $d\ge2$. Is there a field $L\subseteq K^{(d)}$ with property \textup{(N)} such that $K^{(d)}=K^{(d)}_{\rm ab}L$?}
\end{question}

\medskip
\noindent
If $K^{(d)}$ has property (N), then $L=K^{(d)}$ answers the Question positively. The converse is not clear, since a positive answer only writes $K^{(d)}$ as the compositum of two fields with property (N), namely $K^{(d)}_{\rm ab}$ and $L$, and, as we have just seen, property (N) need not pass to such composita. Our next theorem shows that, nevertheless, a positive answer to the Question for every $d$ is equivalent to a positive answer to the question of Bombieri and Zannier.

\begin{theorem}\label{Main5}
Let $K$ be a number field. Then the following are equivalent.
\begin{enumerate}[label=\textup{(\alph*)}]
\item For every $d\ge2$, the field $K^{(d)}$ has property \textup{(N)}.
\item For every $d\ge2$, there is a field $L_d\subseteq K^{(d)}$ with property \textup{(N)} such that $K^{(d)}=K^{(d)}_{\rm ab}L_d$.
\end{enumerate}
More precisely, let $d\ge2$ and $D=d^2(d!)^3$. If $K^{(D)}=K^{(D)}_{\rm ab}L$ for a field $L$ with property \textup{(N)}, then $K^{(d)}$ has property \textup{(N)}.
\end{theorem}

The implication (a)$\Rightarrow$(b) is trivial, so the main content of Theorem \ref{Main5} is the converse: a decomposition of $K^{(D)}$ forces property (N) for $K^{(d)}$, without any control of the compositum. For $d=2$ the Question is trivial, as $K^{(2)}$ is abelian over $K$. Our next theorem answers it positively for $d=3$, the first nontrivial case, which supports the approach suggested by Theorem \ref{Main5}.\\

% The reason is a rigidity property of $\Gal(K^{(D)}/K)$: every abelian subgroup of $\Gal(K^{(D)}/K)$ has finite image in $\Gal(K^{(d)}/K)$ (Lemma \ref{lem:abelian8}). Indeed, if $K^{(D)}=K^{(D)}_{\rm ab}L$ with $K\subseteq L$, then $\Gal(K^{(D)}/L)$ is abelian, so $K^{(d)}$ is a finite extension of the subfield $K^{(d)}\cap L$ of $L$, and hence it has property (N) by Lemma \ref{1'2}. To prove Lemma \ref{lem:abelian8}, we note that commuting elements of $\Gal(K^{(D)}/K)$ give rise to Kummer characters $f,g$ of a suitable number field that satisfy $f(a)g(1-a)=f(1-a)g(a)$ for all $a\ne0,1$. By a theorem of Topaz \cite{Topaz} (Theorem C), a space of such characters, any two of which satisfy this relation, has dimension at most $2$.

\begin{theorem}\label{Main4}
Let $K$ be a number field. Then there exists a field $L\subseteq K^{(3)}$ with property \textup{(N)} such that
\[
K^{(3)}=K^{(3)}_{\rm ab}L\qquad\text{and}\qquad K^{(3)}_{\rm ab}\cap L=K^{(2)}.
\]
In particular, $\Q^{(3)}=\Q^{(3)}_{\rm ab} L$ for a field $L$ with property \textup{(N)}.
\end{theorem}

Since $K^{(3)}/K^{(2)}$ is abelian, Theorem \ref{Main4} writes $K^{(3)}$ as the compositum of two fields with property (N), namely $K^{(3)}_{\rm ab}$ and $L$, that are linearly disjoint over $K^{(2)}$. For $K=\Q$, this complements the result of Man, Technau, Widmer and Yatsyna \cite{MTWY} mentioned above, which gives property (N) for a subring of $\Q^{(3)}$ with fraction field $\Q^{(3)}$. The field $L$ in the above theorem is explicit. Moreover, by Theorem \ref{Main5}, an analogue of Theorem \ref{Main4} for every $d$ would answer the question of Bombieri and Zannier positively.\\

\end{samepage}
\subsection{Organization} In Section 2, we collect the results on heights, Galois groups, ramification, Kummer theory and valuations that we use, and also recall the criteria of Bombieri--Zannier (Theorem A) and Widmer (Theorem B) for property (N), as well as a result of Topaz (Proposition \ref{Topaz}). We prove Theorem \ref{Main 2}, Theorem \ref{main-2'}' and Corollary \ref{Q^3} in Section 3. The proofs of Proposition \ref{cor'} and \ref{D8} is given in Section 4. In Section 5, we prove Theorem \ref{Q3}. In Section 6, we construct compositum of $S_3$-extensions with prescribed local behavior, which serve as the building blocks for the proof of Theorem \ref{Main 3} in Section 7. Finally, in Section 8 and Section 9, we give the proofs of Theorem \ref{Main4} and Theorem \ref{Main5}, respectively.

\subsection{Acknowledgment}
I would like to thank Martin Widmer for helpful discussions and for his earlier work, which was the starting point of this paper. I am grateful to Arno Fehm for several fruitful online conversations, and for drawing my attention to the paper of Castillo, which allowed me to extend the earlier version of Theorem~\ref{Main 2} for a more general class of infinite extensions. I also thank Anup Dixit for several discussions and for his comments on an earlier draft of this paper. I would also like to thank DASOM Finally, I would like to thank ChatGPT and Claude to check the proofs, and for pointing out a result of Topaz.

\section{Preliminaries}\label{sec:prelim}

In this section, we fix notation and collect the results that we use.

\subsection{Heights}
For a number field $K$, we denote by $M_K$ the set of all places of $K$. For $v\in M_K$, let $|\cdot|_v$ be the absolute value corresponding to $v$ that extends the usual absolute value on $\Q$, and let $d_v=[K_v:\Q_v]$ be the local degree. The Weil height of a non-zero algebraic number $\alpha\in K$ is defined as
\begin{equation}
h(\alpha)=\frac{1}{[K:\Q]}\sum_{v\in M_K}d_v\log\max\{1,|\alpha|_v\}.
\end{equation}

Explicitly, $|\alpha|_v=|\sigma(\alpha)|$ if $v$ corresponds to an embedding $\sigma\colon K\hookrightarrow\mathbb{C}$, and $|\alpha|_v=p^{-\frac{\operatorname{ord}_{\mathfrak p}(\alpha)}{e(\mathfrak p/p)}}$ if $v$ corresponds to a prime ideal $\mathfrak p$ above $p$. Here $e(\mathfrak p/p)$ denotes the ramification index of $\mathfrak p$ over $p$. The local degrees $d_v$ and the factor $1/[K:\Q]$ ensure that the Weil height does not depend on the choice of number field $K$ containing $\alpha$.\\

\begin{lemma}\label{prop:inertia-estimate}
Let $L / K$ be a Galois extension of number fields and let $\sigma \in \Gal(L / K)$. Let $\frak p$ be a prime of $\mathcal{O}_K$ over the rational prime $p$. Let also $a, b \in \mathbb{N}$ and $\rho>0$. Assume that

$$
\forall \gamma \in \mathcal{O}_L, \quad \forall v|\frak p, \quad| \gamma^a-\left.\sigma(\gamma)^b\right|_v \leq p^{-\rho} .
$$
\noindent
Then for every $\alpha \in L$ such that $\alpha^a \neq \sigma(\alpha)^b$ we have

$$
h(\alpha) \geq \frac{1}{a+b}\left(\frac{\left[K_{\frak p}: \mathbb{Q}_p\right]}{[K: \mathbb{Q}]} \rho \log p-\log 2\right).
$$
\end{lemma}
\begin{proof}
 See \cite[Lemma 2.2]{ADZ}.\\
\end{proof}

\begin{lemma}\label{1'2}
Let $L\subseteq\Qbar$ be a field with property (N). Then every finite extension $M\subseteq\Qbar$ of $L$ has property (N).
\end{lemma}
\begin{proof}
See \cite[Theorem 2.1]{DZ}.\\
\end{proof}

\subsection{Infinite Galois extensions and some group theory}
Let $F/K$ be a Galois extension, possibly of infinite degree. It is well known that the Galois group $\Gal(F/K)$ is a profinite group with the subgroups $\Gal(F/E)$ forming a basis of open neighborhoods of the identity, where $E$ runs over the finite extensions of $K$ contained in $F$. The \textit{Galois correspondence for infinite extensions} states that the map $$E\mapsto\Gal(F/E)$$ 
is an inclusion-reversing bijection between the fields $K\subseteq E\subseteq F$ and the closed subgroups of $\Gal(F/K)$. Moreover, $E/K$ is Galois if and only if $\Gal(F/E)$ is normal in $\Gal (F/K)$, and in this case $$\Gal(E/K)\simeq\Gal(F/K)/\Gal(F/E).$$ 
If $L/K$ is any extension, then restriction gives an isomorphism $\Gal(FL/L)\simeq\Gal(F/F\cap L)$, and if $F$ is the compositum of Galois extensions $F_i/K$, then restriction embeds $\Gal(F/K)$ into $\prod_i\Gal(F_i/K)$.\\

A profinite group is \emph{elementary abelian of exponent $p$} if it is an abelian group of exponent $p$. For instance, $\Gal(K^{(2)}/K)$ is elementary abelian of exponent $2$. A \emph{character} (or \emph{continuous character}) of a profinite group $G$ is a continuous homomorphism $\chi\colon G\to\{\pm1\}$, where $\{\pm1\}$ carries the discrete topology. Equivalently, $\chi$ is a homomorphism whose kernel is open in $G$. If $G=\Gal(F/K)$ for a Galois extension $F/K$, then by the Galois correspondence the kernel of a character $\chi$ of $G$ is $\Gal(F/K_\chi)$ for a field $K\subseteq K_\chi\subseteq F$ with $[K_\chi:K]\le2$. In particular, $\chi$ factors through $\Gal(E/K)$ for every finite Galois extension $E/K$ with $K_\chi\subseteq E\subseteq F$.\\

\begin{lemma}\label{lem:characters}
Let $A$ be a finite elementary abelian $2$-group. Then $A$ has exactly $|A|$ characters, and
\[
\sum_{a\in A}\chi(a)=\begin{cases}|A|&\text{if }\chi=1,\\0&\text{if }\chi\ne1,\end{cases}\qquad\qquad
\sum_{\chi}\chi(a)=\begin{cases}|A|&\text{if }a=1,\\0&\text{if }a\ne1,\end{cases}
\]
where $\chi$ runs over the characters of $A$.\\
\end{lemma}

A profinite group is a \emph{pro-$p$ group} if all its quotients by open normal subgroups are $p$-groups. The closed subgroups and quotients of pro-$p$ groups are again pro-$p$ groups. A \emph{Sylow pro-$p$ subgroup} of a profinite group is a maximal closed subgroup that is a pro-$p$ group.

\begin{lemma}\label{Sylow pro-p}
   Let $p$ be a prime. Every profinite group $G$ has Sylow pro-$p$ subgroups. Moreover, if $\pi\colon G\to G'$ is a continuous surjective homomorphism of profinite groups and $P$ is a Sylow pro-$p$ subgroup of $G$, then $\pi(P)$ is a Sylow pro-$p$ subgroup of $G'$.
\end{lemma}
\begin{proof}
    See  \cite[Chapter 2]{RZ}.\\
\end{proof}

\begin{lemma}\label{lem:sylow-complement}
Let $G$ be a profinite group. If $N$ is a closed normal subgroup of $G$ such that $N$ is a pro-$3$ group and $G/N$ is a pro-$2$ group, then every Sylow pro-$2$ subgroup $P$ of $G$ satisfies $P\cap N=1$ and $PN=G$, so that $P\simeq G/N$.  
\end{lemma}
  \begin{proof}
    The group $P\cap N$ is a closed subgroup of the pro-$2$ group $P$ and of the pro-$3$ group $N$, so all its quotients by open normal subgroups are both $2$-groups and $3$-groups, hence trivial. Thus $P\cap N=1$. By Lemma~\ref{Sylow pro-p}, the image $PN/N$ of $P$ in $G/N$ is a Sylow pro-$2$ subgroup of $G/N$. As $G/N$ is itself a pro-$2$ group, this image is $G/N$, that is, $PN=G$. Finally, the quotient map induces a continuous bijective homomorphism $P\to G/N$, which is an isomorphism, as $P$ is compact.\\
\end{proof}

For subgroups $H$ and $K$ of a group $G$, we denote by $[H,K]$ the subgroup generated by the commutators $[h,k]=hkh^{-1}k^{-1}$ with $h\in H$ and $k\in K$. The \emph{lower central series} of $G$ is defined by $G_0=G$ and $G_{i+1}=[G_i,G]$ for $i\ge0$. The group $G$ is called \emph{nilpotent} if $G_k=1$ for some $k\ge0$, and the least such $k$ is called the \emph{nilpotency class} of $G$. For instance, $G$ is abelian if and only if its nilpotency class is at most $1$, and $G$ has nilpotency class at most $2$ if and only if all commutators in $G$ are central. The \emph{normal closure} of a subset $S\subseteq G$ is the smallest normal subgroup of $G$ containing $S$, that is, the subgroup generated by the elements $gsg^{-1}$ with $g\in G$ and $s\in S$.\\

We recall the following result from the theory of finite groups.

\begin{lemma}\label{lem:nilpotent}\leavevmode
\begin{enumerate}[(a)]
\item Every finite $p$-group is nilpotent.
\item In a finite nilpotent group, every maximal subgroup is normal.
\item Let $G$ be a finite nilpotent group and let $S\subseteq G$ be a subset whose normal closure is $G$. Then $S$ generates $G$.
\end{enumerate}
\end{lemma}
\begin{proof}
For (a) and (b), see \cite[Section 6.1]{DF}. For (c), if $S$ generated a proper subgroup of $G$, then this subgroup would lie in a maximal subgroup $M$ of $G$, which is normal by (b). Hence the normal closure of $S$ would lie in $M\neq G$, a contradiction.
\end{proof}

\subsection{Ramification}\label{subsec:ramification}
Let $M/K$ be a finite Galois extension of number fields, and let ${\frak P}$ be a prime of $M$ above a prime ${\frak p}$ of $K$. The \emph{inertia group} of ${\frak P}$ is
\[
I_{\frak P}=\{\sigma\in\Gal(M/K):\ \sigma({\frak P})={\frak P} \text{ and } \sigma(x)\equiv x \bmod {\frak P}\ \text{for all } x\in\mathcal O_M\}.
\]

\medskip
% It has order $e({\frak P}/{\frak p})$, and $I_{\tau{\frak P}}=\tau I_{\frak P}\tau^{-1}$ for $\tau\in\Gal(M/K)$. Restriction to a Galois subextension maps $I_{\frak P}$ onto the inertia group of the prime below ${\frak P}$ \cite[Chapter I, \S9]{Neukirch}. For an infinite Galois extension $F/K$, a prime of $F$ is a compatible system of primes of the finite subextensions, and its inertia group is the inverse limit of their inertia groups.
\begin{lemma}\label{lem:inertia}
Let $M/K$ be a finite Galois extension of number fields, and let $\mathfrak P$ be a prime of $M$ above a prime $\mathfrak p$ of $K$.
\begin{enumerate}[(a)]
\item The group $\Gal(M/K)$ acts transitively on the primes of $M$ above $\mathfrak p$, and $I_{\tau\mathfrak P}=\tau I_{\mathfrak P}\tau^{-1}$ for every $\tau\in\Gal(M/K)$. Moreover, $|I_{\mathfrak P}|=e(\mathfrak P/\mathfrak p)$.
\item For every field $E$ with $K\subseteq E\subseteq M$, the inertia group of $\mathfrak P$ in $M/E$ is $I_{\mathfrak P}\cap\Gal(M/E)$.
\item If $K\subseteq E\subseteq E'\subseteq M$ and $E'/E$ is Galois, then restriction maps the inertia group of $\mathfrak P$ in $M/E$ onto the inertia group of $\mathfrak P\cap E'$ in $E'/E$.
\end{enumerate}
\end{lemma}
\begin{proof}
See \cite[Chapter I, \S9]{Neukirch}.\\
\end{proof}

\begin{lemma}\label{1'1}
Let $F_1,F_2$ be finite Galois extensions of $\Q$, and let $p$ be a prime that is unramified in $F_2$. Then restriction maps every inertia group of $F_1F_2/\Q$ above $p$ isomorphically onto an inertia group of $F_1/\Q$ above $p$. In particular, $p$ ramifies in $F_1F_2$ if and only if it ramifies in $F_1$. Moreover, if the inertia groups of $F_1/\Q$ above $p$ coincide, then so do those of $F_1F_2/\Q$.
\end{lemma}
\begin{proof}
The restriction map embeds $\Gal(F_1F_2/\Q)$ into $\Gal(F_1/\Q)\times\Gal(F_2/\Q)$, and it maps an inertia group above $p$ onto the corresponding inertia groups of $F_1/\Q$ and of $F_2/\Q$ (\cite[Chapter I, \S9]{Neukirch}). The latter is trivial, so the image of an inertia group $I$ of $F_1F_2/\Q$ is $I_1\times\{1\}$, where $I_1$ is the corresponding inertia group of $F_1/\Q$. If all the groups $I_1$ coincide, then so do the groups $I$, by injectivity.\\
\end{proof}

\begin{lemma}\label{prop:tame-inertia}
Let $L/K$ be a finite Galois extension of number fields
and let $\mathfrak P$ be a prime of $L$ above a prime
$\mathfrak p$ of $K$ of residue characteristic $p$.
If $p\nmid e(\mathfrak P/\mathfrak p)$, then the inertia
group $I_{\mathfrak P}(L/K)$ is cyclic of order
$e(\mathfrak P/\mathfrak p)$.
\end{lemma}

\begin{proof}
See \cite[Corollary 7.59]{Milne}.\\
\end{proof}

% We also use the following standard facts. By Minkowski's theorem, every finite extension of $\Q$ other than $\Q$ is ramified at some prime. Hence, if $M/\Q$ is finite Galois, then $\Gal(M/\Q)$ is generated by the inertia groups of all primes of $M$. Let $M/K$ be a finite Galois extension of number fields. By the Chebotarev density theorem \cite[Chapter VII, \S13]{Neukirch}, every element of $\Gal(M/K)$ is the Frobenius element at infinitely many primes of $M$ that are unramified over $K$. In particular, the primes of $K$ that split completely in $M$ have Dirichlet density $1/[M:K]$. \\
% By weak approximation, for distinct primes ${\frak p}_1,\dots,{\frak p}_r$ of a number field $K$ and integers $n_1,\dots,n_r$, there is $a\in K^\times$ with $v_{{\frak p}_i}(a)=n_i$ for all $i$.\\

If $F$ is a finite extension of $\Q_p$, then $F^\times/F^{\times2}$ is finite, so $F$ has only finitely many quadratic extensions. In particular, the compositum of all quadratic extensions of the compositum $\Q_2^{(2)}$ of all quadratic extensions of $\Q_2$ is finite over $\Q_2$. Finally, let $k$ be a quadratic field. By the Hasse norm theorem \cite[Chapter VI]{Neukirch}, an element $c\in\Q^\times$ is a norm from $k$ if and only if it is a norm from the completion $k_w$ for every place $w$ of $k$. For $k=\Q(\sqrt p)$, this means that the Hilbert symbols $(c,p)_v$ are trivial at all places $v$ of $\Q$.\\

The following well known lemma is a consequence of the Hermite--Minkowski theorem and plays a crucial role in the proof of property (N) for $K_{\rm ab}^{(d)}$ in \cite{BZ}.

\begin{lemma}\label{abelian}
Fix a number field $K$, an integer $m \geq 1$, and a finite set $P$ of rational primes. Then there are only finitely many finite abelian extensions of $K$ of exponent dividing $m$ that are unramified outside the primes above $P$. 
\end{lemma}
\begin{proof}
See \cite[Lemma 10]{Widmer}.\\
\end{proof}

The following proposition extends the above lemma from abelian to arbitrary Galois extensions of $K$. To the best of our knowledge, it was first observed by Castillo in \cite{Castillo}, where he gave an independent proof and remarked that the result also follows from work of Segal \cite{Segal} and Checcoli \cite{Checcoli13}. For completeness, we give a short proof based on the results of Segal and Checcoli.

\begin{proposition}\label{Main 1}
Fix a number field $K$, an integer $m\ge1$, and a finite set $P$ of rational primes.
Then there are only finitely many finite Galois extensions of $K$ of exponent dividing $m$ that are unramified outside the primes above $P$. 
\end{proposition}

\begin{proof}
Let $F$ be the compositum of all extensions in question. Then $F/K$ is Galois of exponent dividing $m$, and it suffices to show that $F$ is a number field, as a number field has only finitely many subfields.

Let $\tilde K$ and $\tilde F$ be the Galois closures of $K$ and $F$ over $\Q$, so that $\tilde K\subseteq\tilde F$. Then $\tilde F$ is the compositum of the fields $\tilde K\sigma(F)$ with $\sigma\in\Gal(\overline{\Q}/\Q)$, and since $\sigma(K)\subseteq\tilde K$, restriction embeds $\Gal(\tilde K\sigma(F)/\tilde K)$ into $\Gal(\sigma(F)/\sigma(K))\simeq\Gal(F/K)$. Hence $\Gal(\tilde F/\tilde K)$ has exponent dividing $m$, and so $\Gal(\tilde F/\Q)$ has finite exponent. It follows from \cite[Theorem 1.2]{Checcoli13} that $\tilde F$ has uniformly bounded local degrees. In particular, there is $b\ge1$ such that every prime has residue degree at most $b$ in every number field contained in $\tilde F$. Moreover, $\tilde F$ is unramified outside the finite set of primes that lie in $P$ or ramify in $K$. Now, since every finite Galois extension of $\Q$ contained in $\tilde F$ is unramified outside this set and has all residue degrees at most $b$, applying \cite[Corollary 3.2]{Segal} with this set of primes and the bound $b$ shows that $\tilde F$, and hence $F$, is a number field.\\
\end{proof}

\subsection{Discriminants and primes}
We also need the following two lemmas.

\begin{lemma}\label{lem:different}
Let $L/K$ be a finite extension of number fields with different
$\mathfrak{d}_{L/K}$. Let $\mathfrak{P}$ be a prime of $L$ above a prime
$\mathfrak{p}$ of $K$, with ramification index $e=e(\mathfrak{P}/\mathfrak{p})$.
If the residue characteristic of $\mathfrak{p}$ does not divide $e$, then
\[
  v_{\mathfrak{P}}(\mathfrak{d}_{L/K})=e-1.
\]
In particular, if $L/K$ is Galois with inertia group $I_{\mathfrak{P}}$ at
$\mathfrak{P}$, then $v_{\mathfrak{P}}(\mathfrak{d}_{L/K})=\#I_{\mathfrak{P}}-1$.
\end{lemma}
\begin{proof}
See \cite[Appendix~B]{BG}. The last claim follows from
$\#I_{\mathfrak{P}}=e$.\\
\end{proof}

\begin{lemma}\label{lem:chebyshev}
There is an absolute constant $C>0$ such that
\[
  \pi(T)\le C\,\frac{T}{\log T}\qquad\text{for all } T\ge 2.
\]
In particular, $\sum_{p \leq T} \log p \leq \pi(T)\log T \leq CT$ for all $T \geq 2$.
\end{lemma}
\begin{proof}
See \cite[Theorem 4.6]{Apostol}.\\
\end{proof}

\subsection{The Bombieri--Zannier criterion}
For an infinite Galois extension $L/\Q$ and a rational prime $p$, we say that $L$ has finite local degree at $p$ if the completion of $L$ at a prime above $p$ is a finite extension of $\Q_p$. In this case, we denote by $e_p$ and $f_p$ the ramification index and residue degree of this completion over $\Q_p$. In \cite{BZ}, Bombieri and Zannier considered the sum
\begin{equation}\label{local-series}
 \mathfrak S(L) :=\sum_{p\text{ of finite local degree}}
    \frac{\log p}{e_p(p^{f_p}+1)}
\end{equation}
and proved the following.
\begin{thmA}{(Bombieri--Zannier criterion)}\label{BZ2}
    Let $L/\Q$ be an infinite Galois extension. Then 
    $$
    \liminf_{\alpha \in L} h(\alpha) \geq  \frac{1}{2} \mathfrak S(L).
    $$
    Consequently, if $\mathfrak S(L) = \infty$, then $L$ has property (N).
\end{thmA}
\begin{proof}
    See \cite[Theorem 2]{BZ} and the remark following it.
\end{proof}

The above theorem provides a criterion for property (N) in terms of the local behavior of an infinite extension at finite places. Later, Checcoli and Fehm \cite[Proposition 2.6]{CF21} showed that for any $d \geq 2$ both $\mathfrak S(\Q_{\rm ab}^{(d)})$ and $\mathfrak S(\Q^{(d)})$ are finite. Thus, the criterion of Theorem A cannot establish property (N) for $\Q^{(d)}$, nor even for $\Q_{\rm ab}^{(d)}$.\\

\subsection{Widmer's criterion} 
Denote by $\mathfrak d_{M/K}$ the relative discriminant ideal of an extension of number fields $M/K$. Its prime divisors are the primes of $K$ that ramify in $M$. Widmer introduced the invariant
\begin{equation}\label{gamma}
 \gamma(M/K)=\sup_{U\supseteq K}
 N_{U/\Q}(\mathfrak d_{MU/U})^{1/([MU:\Q]\,[MU:U])},
\end{equation}
where $U$ runs over number fields in $\Qbar$ containing $K$. His refined criterion reads as follows.

\begin{thmB}[Widmer \cite{Widmer}]
Let $K$ be a number field and $L/K$ an infinite extension. Suppose that for every real number $C>0$ only finitely many number fields $M$ with $K\subseteq M\subseteq L$ satisfy $\gamma(M/K)\le C$. Then $L$ has property (N).\\
\end{thmB}

If $M/K$ is Galois, Checcoli and Fehm \cite{CF} showed that the supremum in \eqref{gamma} can be taken over $K\subseteq U\subseteq M$.
For $M/\Q$ Galois, this leaves one relative discriminant to estimate for each subgroup of $\Gal(M/\Q)$.

\begin{lemma}\label{Checcoli-Fehm}
If $M/K$ is Galois, the supremum in \textup{(2.3)} may be restricted to the fields $U$ with $K\subseteq U\subseteq M$.
\end{lemma}
\begin{proof}
    See \cite[Corollary 5]{CF}.\\
\end{proof}

\subsection{Kummer theory and valuations}
Let $n\ge2$ and let $F$ be a field of characteristic $0$ containing the group $\mu_n$ of $n$-th roots of unity. Note that $F$ may have infinite degree over $\Q$. For a subgroup $H\subseteq F^\times/(F^{\times})^n$, denote by $F(\sqrt[n]H)$ the field generated over $F$ by the $n$-th roots of representatives of the elements of $H$.\\

\begin{lemma}\label{Kummer}
  The map $H\mapsto F(\sqrt[n]H)$ is an inclusion-preserving bijection between subgroups of $F^\times/F^{\times n}$ and abelian extensions of $F$ of exponent dividing $n$, which respects sums and intersections, that is, $F(\sqrt[n]{H_1H_2})=F(\sqrt[n]{H_1})F(\sqrt[n]{H_2})$ and $F(\sqrt[n]{H_1\cap H_2})=F(\sqrt[n]{H_1})\cap F(\sqrt[n]{H_2})$. Moreover, $\Gal(F(\sqrt[n]H)/F)\simeq\operatorname{Hom}(H,\mu_n)$ via the map 
    $$\sigma \longmapsto \varphi_\sigma $$
    for $\sigma \in \Gal(F(\sqrt[n]H)/F)$, where $ \varphi_\sigma(h)=\sigma(\sqrt[n]h)/\sqrt[n]h$ for $h \in H$. We call $\varphi_\sigma$ the \emph{Kummer coordinates} of $\sigma$. In particular, $\sigma\in\Gal(F(\sqrt[n]H)/F)$ is trivial if $\varphi_\sigma(h)=1$ for all $h$ in a set of generators of $H$, and $[F(\sqrt[n]H):F]=|H|$ if $H$ is finite.
\end{lemma}
\begin{proof}
    See \cite[Chapter VI, \S8]{Lang}.\\
\end{proof}
 % Note that for fix primitive $n$-th root of unity $\zeta$, every $\sigma\in\Gal(\overline F/F)$ defines a \emph{Kummer character} $$f_\sigma\colon F^\times\to\Z/n\Z$$ by the map $\sigma(a^{1/n})=\zeta^{f_\sigma(a)}a^{1/n}$. It does not depend on the choice of $a^{1/n}$, and $f_{\sigma\tau}=f_\sigma+f_\tau$.\\
  For a fixed primitive $n$-th root of unity $\zeta$, every $\sigma\in\Gal(\overline F/F)$ defines a \emph{Kummer character} $$f_\sigma\colon F^\times\to\Z/n\Z$$ by  $\sigma(a^{1/n})=\zeta^{f_\sigma(a)}a^{1/n}$. It does not depend on the choice of $a^{1/n}$, and $f_{\sigma\tau}=f_\sigma+f_\tau$. Moreover, $f_\sigma$ is a homomorphism that is trivial on $F^{\times n}$, and if $H$ is a subgroup of $F^\times/F^{\times n}$, then the Kummer coordinates of the restriction of $\sigma$ to $F(\sqrt[n]H)$ are given by $h\mapsto\zeta^{f_\sigma(h)}$. Since $f_\sigma$ only depends on the action of $\sigma$ on the $n$-th roots of elements of $F^\times$, the same formula defines $f_\sigma$ for every $\sigma\in\Gal(L/F)$, where $L/F$ is any Galois extension containing an $n$-th root of every element of $F^\times$.\\

A \emph{valuation} of a field $F$ is a surjective homomorphism $v$ from $F^\times$ onto an ordered abelian group $\Gamma_v$ such that $v(x+y)\ge\min\{v(x),v(y)\}$. Its valuation ring $\mathcal O_v=\{a\in F: v(a)\ge0\}$ has maximal ideal ${\frak m}_v=\{a: v(a)>0\}$ and unit group $\mathcal O_v^\times = \{a: v(a)=0\}$, and $\Gamma_v\simeq F^\times/\mathcal O_v^\times$. It is well known that a nontrivial valuation of a number field is equivalent to a $\frak p$-adic valuation~\cite{EP}, so $\Gamma_v$ is trivial or infinite cyclic.\\

% A \emph{valuation} of a field $F$ is a surjective homomorphism $v$ from $F^\times$ onto an ordered abelian group $\Gamma_v$ such that $v(x+y)\ge\min\{v(x),v(y)\}$. Its valuation ring $\mathcal O_v=\{a\in F: v(a)\ge0\}$ has maximal ideal ${\frak m}_v=\{a: v(a)>0\}$ and unit group $\mathcal O_v^\times = \{a: v(a)=0\}$ such that $\Gamma_v\simeq F^\times/\mathcal O_v^\times$. It is well known that a nontrivial valuation of a number field is equivalent to a $\frak p$-adic valuation, so $\Gamma_v$ is trivial or infinite cyclic.\\

We need the following ramification property of Kummer extensions. \\

\begin{lemma}\label{lem:kummer-ram}
Let $E$ be a number field containing $\mu_p$ for a prime $p$, let $\mathfrak P$ be a prime of $E$ not above $p$, and let $a\in E^\times$.
\begin{enumerate}[(a)]
\item If $v_{\mathfrak P}(a)=0$, then $\mathfrak P$ is unramified in $E(\sqrt[p]a)$.
\item If $v_{\mathfrak P}(a)\not\equiv0\pmod p$, then $[E(\sqrt[p]a):E]=p$ and $\mathfrak P$ is totally ramified in $E(\sqrt[p]a)$.
\end{enumerate}
\end{lemma}
\begin{proof}
See \cite[Chapter~III, \S2, Lemma~5]{Birch}.\\
\end{proof}
% \begin{proof}
%     \begin{proof}
% Let $E'=E(\sqrt[p]{a})$ and let $\mathfrak P'$ be a prime of $E'$ above $\mathfrak P$. Since $\mu_p\subseteq E$, the extension $E'/E$ is Galois.

% (a) As $v_{\mathfrak P}(a)=0$, we can write $a=y/s$ with $y,s\in\mathcal O_E\setminus\mathfrak P$. Replacing $a$ by $s^pa$, which does not change $E'$, we may assume that $a\in\mathcal O_E\setminus\mathfrak P$, so that $\sqrt[p]{a}\in\mathcal O_{E'}\setminus\mathfrak P'$. Let $\tau$ lie in the inertia group of $\mathfrak P'$ in $E'/E$, and write $\tau(\sqrt[p]{a})=\zeta\sqrt[p]{a}$ with $\zeta\in\mu_p$. Then $(\zeta-1)\sqrt[p]{a}=\tau(\sqrt[p]{a})-\sqrt[p]{a}\in\mathfrak P'$, and hence $\zeta-1\in\mathfrak P'$. If $\zeta\neq1$, then $p=\prod_{j=1}^{p-1}(1-\zeta^j)$ lies in $\mathfrak P'$, which contradicts $\mathfrak P\nmid p$. Thus $\zeta=1$, so $\tau=1$, and $\mathfrak P$ is unramified in $E'$ by Lemma~\ref{lem:inertia}(a).

% \medskip
% (b) Let $e=e(\mathfrak P'/\mathfrak P)$. Then $p\,v_{\mathfrak P'}(\sqrt[p]{a})=v_{\mathfrak P'}(a)=e\,v_{\mathfrak P}(a)$. As $p\nmid v_{\mathfrak P}(a)$, it follows that $p\mid e$. Since $e\le[E':E]\le p$, we obtain $e=[E':E]=p$.
% \end{proof}
% \end{proof}
% Let $K$ be a number field containing $\mu_p$ for a prime $p$, let $\frak P$ be a prime of $K$ not above $p$, and let $a \in K^\times$. If the valuation $v_\frak P(a)=0$, then $K(\sqrt[p]a)/B$ is unramified at $\frak P$, and if $v_\frak P(a)\not\equiv0\pmod p$, then $\frak P$ is totally ramified in $K(\sqrt[p]a)$.\\

The following proposition is the main ingredient in the proof of Theorem \ref{Main5} and follows from deep work of Topaz \cite{Topaz}.\\

\begin{proposition}\label{Topaz}
Let $p$ be a prime and $F$ a field of characteristic different from $p$ containing $\mu_{2p}$. Let $V\subseteq\operatorname{Hom}(F^\times,\Z/p\Z)$ be a subgroup, that is, an $\mathbb{F}_p$-subspace of the $\mathbb{F}_p$-vector space $\operatorname{Hom}(F^\times,\mathbb{Z}/p\mathbb{Z})$, such that
\[
f(a)g(1-a)=f(1-a)g(a)\qquad\text{for all } f,g\in V \text{ and } a\in F\setminus\{0,1\}.
\]
Then there is a valuation $v$ of $F$ such that every $f\in V$ is trivial on $1+{\frak m}_v$ and the image of $V$ under the restriction map $\operatorname{Hom}(F^\times,\mathbb{Z}/p\mathbb{Z})\to\operatorname{Hom}(\mathcal O_v^\times,\mathbb{Z}/p\mathbb{Z})$ has dimension at most $1$ over $\mathbb{F}_p$.
\end{proposition}
\begin{proof}
This follows from \cite[Theorem 5, §3.4]{Topaz} by taking \(n=1\) and \(\ell=p\).
\end{proof}

\noindent
\textbf{Remark.} In particular, if $F$ is a number field, then $\dim_{\mathbb{F}_p}V\le2$. Indeed, the elements of $V$ that are trivial on $\mathcal O_v^\times$, that is, the kernel of the restriction map above, factor through $F^\times/\mathcal O_v^\times\simeq\Gamma_v$, which is trivial or infinite cyclic, and so they form a subspace of dimension at most $1$, as $\dim_{\mathbb{F}_p}\operatorname{Hom}(\Gamma_v,\mathbb{Z}/p\mathbb{Z})\le1$. Together with the bound for the image, this gives $\dim_{\mathbb{F}_p}V\le2$.

\section{Proofs of Theorem \ref{Main 2}, Corollary \ref{Q^3} and Theorem \ref{main-2'}'}\label{sec:proof}

The key ingredient in the proofs of Theorem \ref{Main 2} and Theorem \ref{main-2'}' is Proposition \ref{Main 1}. 

\begin{proof}[\bf Proof of Theorem \ref{Main 2}]
Let $F/K$ be a Galois extension of exponent dividing $m$, and let $S$ be a subset of $F$. If $S$ has property (N), then for every $T>0$ the set $S(T)$ is finite, and $\Ram_K(S,T)$ is the union of the finitely many finite sets of primes below the primes of $K$ that ramify in $K(\alpha)/K$ with $\alpha\in S(T)$. This proves the forward implication.

\medskip
Conversely, fix $T>0$ and assume that the set $P_T=\Ram_K(S,T)$ is finite. For $\alpha\in S(T)$, let $M_\alpha$ be the Galois closure of $K(\alpha)/K$.
Note that $M_\alpha$ lies in $F$ since $F/K$ is Galois. Moreover, for any prime $v$ of $K$ not lying above $P_T$, the extension $K(\alpha)/K$ is unramified at $v$. As $M_\alpha$ is the compositum of the conjugates of $K(\alpha)$ over $K$, the prime $v$ is also unramified in $M_\alpha$. Hence, $M_\alpha$ is unramified at every prime of $K$ outside the primes above $P_T$. Since $M_\alpha/K$ is a finite Galois subextension of $F/K$, it has exponent dividing $m$, hence Proposition \ref{Main 1} leaves only finitely many possibilities for $M_\alpha$.

\medskip
The compositum of all such $M_\alpha$ is therefore a number field containing $S(T)$, and Northcott's theorem implies that $S(T)$ is finite. Since $T$ was arbitrary, this proves the converse.\\
\end{proof}

\begin{proof}[\bf Proof of Corollary \ref{Q^3}]
Let $b$ be a bound for the local degrees of $F$, and let $\tilde F$ be the Galois closure of $F$ over $\Q$. Every finite Galois extension of $\Q$ contained in $\tilde F$ lies in the Galois closure $N$ of some number field $E\subseteq F$. Let $\tau\in\Gal(N/\Q)$. By the Chebotarev density theorem, $\tau$ is the Frobenius element at some prime $\mathfrak P$ of $N$ above a prime $p$ unramified in $N$, so the order of $\tau$ is $[N_{\mathfrak P}:\Q_p]$. Since $N$ is the compositum of the conjugates $\sigma(E)$ of $E$, the field $N_{\mathfrak P}$ is the compositum of the completions of the fields $\sigma(E)$ at the primes below $\mathfrak P$. These are unramified extensions of $\Q_p$ of degree at most $b$, as $\sigma(E)\cong E\subseteq F$. Hence they all lie in the unramified extension of $\Q_p$ of degree $\lcm(1,\dots,b)$, and so the order of $\tau$ divides $\lcm(1,\dots,b)$. Thus $\tilde F/\Q$ has exponent dividing $\lcm(1,\dots,b)$, and Theorem \ref{Main 2}, applied with $K=\Q$, with $\tilde F$ in place of $F$ and with $S=F$, proves the first claim. The second claim follows from Theorem 1 applied with $F=S=K^{(d)}$, since $K^{(d)}/K$ has exponent dividing $\lcm(1,\dots,d)$.\\
\end{proof}

\begin{proof}[\bf Proof of Theorem \ref{main-2'}']
If $S$ has property (N), then $\Ram_\Q(S,T)$ is finite for every $T>0$, as in the proof of Theorem 1. Conversely, fix $T>0$. Then the set
\[
P_T=\bigl(\Ram_\Q(S,T)\setminus\Ram(L)\bigr)\cup\bigl(\Ram(L)\cap\Ram(F)\bigr)
\]
is finite. Let $\alpha\in S(T)$. Choose finite Galois extensions $L'\subseteq L$ and $F'\subseteq F$ of $\Q$ with $\alpha\in L'F'$, let $M_\alpha$ be the Galois closure of $\Q(\alpha)$, and put $F_\alpha=L'M_\alpha\cap F'$. Restriction identifies $\Gal(L'F'/L')$ with $\Gal(F'/F'\cap L')$, so every field $E$ with $L'\subseteq E\subseteq L'F'$ satisfies $E=L'(E\cap F')$. In particular, $L'M_\alpha=L'F_\alpha$.

\medskip
The field $F_\alpha$ is a finite Galois extension of $\Q$ contained in $F$, so its exponent divides the exponent $m$ of $\Gal(F/\Q)$. It is unramified outside $P_T$. Indeed, let $p\in\Ram(F_\alpha)$. If $p\in\Ram(L)$, then $p\in\Ram(L)\cap\Ram(F)\subseteq P_T$. Otherwise $p$ ramifies in $L'M_\alpha$ but not in $L'$, hence in $M_\alpha$ by Lemma \ref{1'1}, and so in $\Q(\alpha)$, as in the proof of Theorem \ref{Main 2}. Thus $p\in P_T$. By Proposition \ref{Main 1}, only finitely many fields $F_\alpha$ occur. Their compositum $F_T$ is a number field with $\alpha \in  L'F_\alpha\subseteq LF_T$ for every $\alpha \in S(T)$, and $S(T)$ is finite by Lemma \ref{1'2}.\\
\end{proof}

\section{Proof of Proposition \ref{cor'} and Proposition \ref{D8}}

\begin{proof}[\bf Proof of Proposition \ref{cor'}]
Let $F=\Q(\zeta_m,\sqrt[m]{a}:a\in A)$, so that $L(\zeta_m,\sqrt[m]{a}:a\in A)=LF$. By Kummer theory, $F/\Q(\zeta_m)$ is abelian of exponent dividing $m $, and $\Gal(\Q(\zeta_m)/\Q)\simeq(\mathbb{Z}/m\mathbb{Z})^\times$ has order $\varphi(m)$, so $F/\Q$ has exponent dividing $m\cdot\varphi(m)$. Since $\operatorname{disc}(x^m-a)=\pm m^ma^{m-1}$, every prime that ramifies in $F$ divides $m$ or an element of $A$, so $\Ram(L)\cap\Ram(F)$ is finite by assumption. Thus $F$ satisfies the hypotheses of Theorem \ref{main-2'}'.

\medskip
Fix $T>0$, let $\alpha\in LF$ with $h(\alpha)\le T$, and let $p\nmid m$ be a rational prime with $p\notin\Ram(L)$ that ramifies in $\Q(\alpha)$. We show that $\log p\le m(2T+\log2)$. Choose a finite Galois extension $L'\subseteq L$ of $\Q$ and a finite set $B\subseteq A$ with $\alpha\in L'(\zeta_m,\sqrt[m]{a}:a\in B)$. Writing $a=p^{k_a}u_a$ with $p\nmid u_a$ for $a\in B$, we set $E_0=L'(\zeta_m,\sqrt[m]{u_a}:a\in B)$ and $E=E_0(\sqrt[m]{p})$. Both fields are Galois over $\Q$, and $\alpha\in E$, since $(\sqrt[m]{p})^{k_a} \cdot \sqrt[m]{u_a}$ is an $m$-th root of $a$.

\medskip
Note that $E_0$ is unramified at $p$, as $p\notin\Ram(L)$ and $p\nmid mu_a$ for every $a\in B$. On the other hand, $x^m-p$ is Eisenstein at $p$, so $p$ is totally ramified in $\Q(\sqrt[m]{p})\subseteq E$. Let $\mathfrak{P}$ be a prime of $E$ above $p$ and $\mathfrak{p}=\mathfrak{P}\cap E_0$. Using multiplicativity of ramification indices in the towers $\Q\subseteq E_0\subseteq E$ and $\Q\subseteq\Q(\sqrt[m]{p})\subseteq E$, we get
\[
m\le e(\mathfrak{P}/p)=e(\mathfrak{P}/\mathfrak{p})\le[E:E_0]\le m.
\]
Hence $e(\mathfrak{P}/p)=m$ and $\mathfrak{p}$ is totally ramified in $E/E_0$, so the inertia group of $\mathfrak{P}$ in $E/E_0$ is the whole group $\Gal(E/E_0)$.

Since $\Q(\alpha)$ is ramified at $p$ while $E_0$ is not, $\alpha\notin E_0$, and there exists $\sigma\in\Gal(E/E_0)$ with $\sigma\alpha\neq\alpha$. As $\sigma$ lies in the inertia group of every prime of $E$ above $p$, using the definition of inertia and the normalization of absolute values, for every $w\mid p$ and every $\gamma\in\mathcal{O}_E$ we have
\[
|\gamma-\sigma\gamma|_w\le p^{-1/m}.
\]
From here, Lemma \ref{prop:inertia-estimate} with $K=\Q$, $\rho=1/m$ and $a=b=1$, together with the fact that $h(\alpha)\le T$, implies that $\log p\le m(2T+\log2)$. Hence $\Ram_\Q(LF,T)\setminus\Ram(L)$ is finite, as it consists of primes dividing $m$ or satisfying this bound. As $T$ was arbitrary, applying Theorem \ref{main-2'}' with $S=LF$ completes the proof.\\
\end{proof}

\begin{proof}[\bf Proof of Proposition \ref{D8}]
Let $F$ be the compositum of all quadratic extensions of $\Q^{(2)}$. Then $F/\Q$ is Galois of exponent dividing $4$, and $D_{\mathcal P}\subseteq F$, since $M^{\rm ab}\subseteq\Q^{(2)}$ and $[M:M^{\rm ab}]=2$ for every $M$ as above. By Theorem \ref{Main 2}, applied with $K=\Q$ and $S=\bigcup_{\mathcal P} D_{\mathcal P}$, it suffices to show that $\Ram_\Q(S,T)$ is finite for every $T>0$.

Let $G_{\mathcal P}=\Gal(D_{\mathcal P}/\Q)$ and $A=\Gal(D_{\mathcal P}/\Q^{(2)})$. For each $M$ as above, $M\cap\Q^{(2)}=M^{\rm ab}$, so restriction identifies $\Gal(M\Q^{(2)}/\Q^{(2)})$ with $\Gal(M/M^{\rm ab})$, the center of $\Gal(M/\Q)$, of order $2$. As $G_{\mathcal P}$ embeds into $\Gal(\Q^{(2)}/\Q)\times\prod_M\Gal(M/\Q)$, the group $A$ is central in $G_{\mathcal P}$, has exponent dividing $2$, and $G_{\mathcal P}/A$ is abelian. Moreover, let $\ell\ne\ell'$ be odd primes with $\{\ell,\ell'\}\notin{\mathcal P}$, and let $\sigma,\sigma'$ lie in inertia groups above $\ell,\ell'$. Then $\sigma\sigma'=\sigma'\sigma$. Indeed, $[\sigma,\sigma']\in A$. Let $M$ be as above with $M^{\rm ab}=\Q(\sqrt p,\sqrt q)$. Since $\{\ell,\ell'\}\ne\{p,q\}$, one of $\ell,\ell'$, say $\ell$, is not in $\{p,q\}$. As $\ell$ is odd, it is unramified in $M^{\rm ab}$, so the restriction of $\sigma$ to $M$ lies in $\Gal(M/M^{\rm ab})$, which is central. Hence $\sigma$ and $\sigma'$ commute on $M$.

\medskip
Now fix $T>0$, a set ${\mathcal P}$ as above and $\alpha\in D_{\mathcal P}$ with $h(\alpha)\le T$. Let $E$ be the Galois closure of $\Q(\alpha)$, $G=\Gal(E/\Q)$, and $P$ the set of odd primes that ramify in $\Q(\alpha)$, with $k=|P|$. As $G$ is a quotient of $G_{\mathcal P}$, the map $g\mapsto[g,x]=gxg^{-1}x^{-1}$ is, for every $x\in G$, a homomorphism into a group of exponent dividing $2$. For $\ell\in P$, choose a prime $\frak P_\ell$ of $E$ above $\ell$ whose inertia group $I_\ell$ does not fix $\alpha$. By Lemma \ref{prop:tame-inertia}, $I_\ell$ is cyclic of order $e_\ell\le4$; let $\sigma_\ell$ be a generator, so that $\sigma_\ell\alpha\ne\alpha$. Let $I_2$ be the inertia group of a prime of $E$ above $2$. Then $|I_2|\le B$, where $B$ is the degree over $\Q_2$ of the compositum of all quadratic extensions of $\Q_2^{(2)}$, which is finite (see Section \ref{subsec:ramification}).

\medskip
Since $G$ has exponent dividing $4$, it is a $2$-group, and hence nilpotent by Lemma~\ref{lem:nilpotent}(a). As $\Q$ has no nontrivial unramified extension, $G$ is generated by the inertia groups of the primes of $E$. Only $2$ and the primes in $P$ can ramify in $E$, so by Lemma~\ref{lem:inertia}(a) every nontrivial inertia group of $E/\Q$ is conjugate to $I_2$ or to one of the groups $I_\ell=\langle\sigma_\ell\rangle$ with $\ell\in P$. Thus the normal closure of $I_2\cup\{\sigma_\ell:\ell\in P\}$ is $G$, and Lemma~\ref{lem:nilpotent}(c) shows that $G$ is generated by $I_2$ and the $\sigma_\ell$ with $\ell\in P$.

% Since $\Q$ has no nontrivial unramified extension and every maximal subgroup of the nilpotent group $G$ is normal, $G$ is generated by $I_2$ and the $\sigma_\ell$ with $\ell\in P$.

\medskip
For $\ell\in P$, let $d_\ell$ be the number of $\ell'\in P$ such that $\sigma_\ell$ and $\sigma_{\ell'}$ do not commute. By the above, $\{\ell,\ell'\}\in{\mathcal P}$ for each such $\ell'$, so $\sum_{\ell\in P}d_\ell\le2k$ by the assumption on ${\mathcal P}$. The group $C_\ell=\{[g,\sigma_\ell]:g\in G\}$ is generated by $[I_2,\sigma_\ell]$ and the $[\sigma_{\ell'},\sigma_\ell]$, so $|C_\ell|\le2^{d_\ell}B$. As $g\sigma_\ell g^{-1}=[g,\sigma_\ell]\sigma_\ell$, the centralizer $Z_\ell$ of $\sigma_\ell$ has index at most $2^{d_\ell}B$ in $G$. Let $K_\ell=E^{Z_\ell}$ and $\frak p=\frak P_\ell\cap K_\ell$. The primes of $E$ above $\frak p$ are the $\tau\frak P_\ell$ with $\tau\in Z_\ell$, and their inertia groups contain $\tau\sigma_\ell\tau^{-1}=\sigma_\ell$. Thus $|\gamma-\sigma_\ell\gamma|_v\le\ell^{-1/e_\ell}$ for all $\gamma\in\mathcal O_E$ and $v\mid\frak p$, and Lemma \ref{Main 1}, applied to $E/K_\ell$ with $a=b=1$ and $\rho=1/e_\ell$, gives
\begin{equation}\label{eq:D8}
\log\ell\ \le\ e_\ell\,[K_\ell:\Q]\,(2T+\log2)\ \le\ 2^{d_\ell+2}B\,(2T+\log2).
\end{equation}
Since $\sum_\ell d_\ell\le2k$, fewer than $k/2$ of the $\ell\in P$ have $d_\ell\ge5$. By \eqref{eq:D8}, the others lie in the finite set $P_T$ of primes $\ell$ with $\log\ell\le64B(2T+\log2)$. Hence $k<2|P_T|$, so $d_\ell<2|P_T|$ for all $\ell\in P$, and \eqref{eq:D8} gives $\log\ell\le2^{2|P_T|+2}B(2T+\log2)$ for all $\ell\in P$. This bound depends only on $T$, so $\Ram_\Q(S,T)$ is finite, and Theorem \ref{Main 2} completes the proof.
\end{proof}

\section{Proof of Theorem \ref{Q3}}
The Galois group of every finite Galois extension of $\Q$ contained in $\Q^{(3)}$ is a quotient of a subgroup of $S_3^n$ for some integer $n\ge1$. Thus $\Q^{(3)}/\Q$ has exponent dividing six. Hence Theorem \ref{Main 2} applies to $\Q^{(3)}$, but it still requires control of all ramified primes. The group structure of $S_3$ lets us reduce the ramification condition in Theorem \ref{Main 2} to quadratic subfields.\\

Recall the following notation defined before Theorem \ref{Q3}. For $\alpha\in\Q^{(3)}$, let $M_\alpha$ be the Galois closure of $\Q(\alpha)/\Q$, and $E_\alpha=M_\alpha\cap\Q^{(2)}$. Further, define $E_T$ as the compositum of all $E_\alpha$ with $\alpha\in\Q^{(3)}$ and $h(\alpha)\le T$.\\

Every finite subextension of $\Q^{(2)}/\Q$ lies in a finite multiquadratic field, and is therefore itself multiquadratic, since quotients of elementary abelian $2$-groups are elementary abelian $2$-groups. Thus $E_\alpha$ is precisely the field generated by all quadratic subfields of $M_\alpha$.\\

\noindent
\textbf{Remark.} It is important to consider the Galois closure in the above formulation. For example, if $\alpha$ is a root of $x^3-x-1$, then $\Q(\alpha)$ has degree three and contains no quadratic field, but $M_\alpha$ contains $\Q(\sqrt{-23})$. In general, for any non-Galois cubic field $F=\Q(\alpha)$, the quadratic resolvent $\Q(\sqrt{\operatorname{disc}(F)})$
is the unique quadratic subfield of $M_\alpha$, whereas
$F$ itself contains no quadratic subfield.\\

\begin{lemma}\label{q3}
    Let $\alpha \in \Q^{(3)}$. Then $M_\alpha/E_\alpha$ is abelian of exponent dividing three, and a prime $p$ ramifies in $E_\alpha$ if and only if its ramification index in $M_{\alpha}$ is even.
\end{lemma}
\begin{proof}
    The Galois closure \(M_\alpha\) of $\Q(\alpha)$ is contained in a finite compositum \(F\) of Galois closures of number fields of degree at most three. Thus
\[
H:=\Gal(F/\mathbb Q)\subseteq S_3^n
\]
for some \(n\ge1\). Since \(A_3\) is the cyclic subgroup of $S_3$ of order three, the subgroup \(V=H\cap A_3^n \leq H\) is abelian of exponent dividing three. Moreover, we have
\[
H/V\hookrightarrow S_3^n/A_3^n\simeq C_2^n.
\]
Let \(V_\alpha\) be the image of \(V\) under the restriction map
\(
H\twoheadrightarrow Gal(M_\alpha/\mathbb Q)
\). Then \(V_\alpha\) is abelian of exponent dividing three, while \(\Gal(M_\alpha/\mathbb Q)/V_\alpha\) is abelian of exponent dividing two. 

We now show that \(M_\alpha^{V_\alpha}=E_\alpha\), where $M_\alpha^{V_\alpha}$ is the fixed field of $V_\alpha$ in $M_\alpha$. Since \(\Gal(M_\alpha/\mathbb Q)/V_\alpha\) is abelian of exponent dividing two, its corresponding fixed field is multiquadratic. Hence
\(
M_\alpha^{V_\alpha}\subseteq
M_\alpha\cap\mathbb Q^{(2)}=E_\alpha
\). On the other hand,
\(
[E_\alpha:M_\alpha^{V_\alpha}]
\)
divides both
\[
[M_\alpha:M_\alpha^{V_\alpha}]=|V_\alpha|,
\]
which is a power of three, and \([E_\alpha:\mathbb Q]\), which is a power of two. Therefore, 
\[
M_\alpha^{V_\alpha}=E_\alpha.
\]
In particular, \(M_\alpha/E_\alpha\) is abelian of exponent dividing three. Using multiplicativity of ramification indices in the tower $\Q \subseteq E_\alpha \subseteq M_\alpha$, we get
\[
e_p(M_\alpha/\mathbb Q)
=e(\mathfrak P/\mathfrak p)e(\mathfrak p/p),
\]
where $\mathfrak P$ and $\mathfrak p$ are primes above $p$ in $M_\alpha$ and $E_\alpha$, respectively. Since $e(\mathfrak P/\mathfrak p)$ divides $[M_\alpha : E_\alpha]$, a power of $3$, and $e(\frak{p}/p)$ divides $[E_\alpha : \Q]$, a power of $2$, we obtain
\[
2\mid e_p(M_\alpha/\mathbb Q)
\iff 2\mid e_p(E_\alpha/\mathbb Q)
\iff p\text{ ramifies in }E_\alpha.
\]
\end{proof}

\begin{proof}[\bf Proof of Theorem \ref{Q3}] \textbf{$(a)\Rightarrow(b)$ } Fix $T>0$. By assumption, there are only finitely many $\alpha\in\Q^{(3)}$ with $h(\alpha)\le T$. Consequently, $E_T$ is a compositum of finitely many number fields and is therefore a number field.\\

\noindent
\textbf{$(b)\Rightarrow(c)$ } Fix $T>0$ and let $\alpha\in\Q^{(3)}$ with $h(\alpha)\le T$. By Lemma \ref{q3}, if $2\mid e_p(M_\alpha/\Q)$, then $p$ ramifies in $E_\alpha$. Since $E_\alpha\subseteq E_T$ and $E_T$ is a number field by assumption, $2\mid e_p(M_\alpha/\mathbb Q)$ implies $p$ ramifies in $E_T$. Since only finitely many rational primes ramify in the number field \(E_T\), we are done.\\  

\noindent
\textbf{$(c)\Rightarrow(b)$ }
Assume $(c)$ holds and fix $T>0$. Then, by Lemma \ref{q3}, there exists a finite set \(P_T\) of rational primes such that every \(E_\alpha\), with \(h(\alpha)\le T\), is unramified outside \(P_T\). Since each \(E_\alpha/\mathbb Q\) is abelian of exponent dividing two, Lemma \ref{abelian} shows that only finitely many distinct fields $E_\alpha$ occur, hence $E_T$ is a number field.\\

\noindent
\textbf{$(b)\Rightarrow(a)$ } Fix $T >0$. By assumption $E_T$ is a number field. Let $\alpha\in\Q^{(3)}$ with $h(\alpha)\le T$. Since $E_\alpha \subseteq E_T\subseteq\Q^{(2)}$, we have $E_T\cap M_\alpha=E_\alpha$, so restriction gives
\[
\Gal(E_TM_\alpha/E_T)\simeq\Gal(M_\alpha/E_\alpha),
\]
which is abelian of exponent dividing $3$ by Lemma \ref{q3}. Hence $E_TM_\alpha$ is a compositum of cyclic cubic extensions of $E_T$, and $\alpha\in E_TM_\alpha\subseteq(E_T)^{(3)}_{\rm ab}$. Since $E_T$ is a number field, $(E_T)^{(3)}_{\rm ab}$ has property (N) by \cite[Theorem 1]{BZ}. Hence there are only finitely many $\alpha\in\Q^{(3)}$ with $h(\alpha)\le T$. As $T$ was arbitrary, $\Q^{(3)}$ has property (N).
\end{proof}

\section{A cubic construction inside $\Q^{(3)}$}\label{sec:example}

We use the splitting fields $E_a$ of a single family of polynomials
\[
 f_a(x)=x^3-x^2-a,\qquad
 \Delta_a=\operatorname{disc}(f_a)=-a(27a+4),\qquad a\in\Z_{>0}.
\]
We choose a family of cubic polynomials so that every prime that ramifies in one of their splitting fields ramifies in many of them. This ensures that each inertia generator has many conjugates, which in turn keeps Widmer's invariant small.

\medskip
We begin by prescribing the splitting behavior at finitely many primes. We then successively discard those cubics whose discriminants have a prime factor occurring too rarely among the remaining discriminants.

\begin{lemma}\label{cubic-selection}
Let $P,Q$ be disjoint finite sets of primes with $2,3\in Q$.
Assume every $p\in P$ splits completely in $E_1$. 
For all sufficiently large $X$ we can choose at least $cX$ integers
$1\le a\le X$, with $c>0$ depending only on $P,Q$, such that
\begin{enumerate}[(a)]
\item Each $p\in P$ splits completely in each $E_a$, and every $q\in Q$
is unramified of residue degree three in each $E_a$.
\item Each $E_a$ has Galois group $S_3$ and $\Delta_a$ is squarefree.
\item Each prime dividing one of the $\Delta_a$ divides at least
$2\log X$ of them.
\end{enumerate}
\end{lemma}

\begin{proof}
Fix $P$ and $Q$ throughout the proof and set $$m=\prod_{\ell\in P\cup Q}\ell.$$ 
We will show that $c=1/(4m)$ works for all sufficiently large $X$. The proof has three steps. First, we find one arithmetic progression on which all the local conditions
hold. The second step removes the parameters whose discriminant is not squarefree. In the last step, we use an elementary sieving argument to ensure that every prime dividing a discriminant divides many discriminants.

\bigskip
\noindent\emph{Step 1.}
Fix $p\in P$ and denote by $\Q_p$ the $p$-adic completion of $\Q$. Since $p$ splits completely in $E_1$, the completion
of $E_1$ at any prime above $p$ is $\Q_p$. In particular, if 
$r_1,r_2,r_3$ are the three roots of $f_1$ in $E_1$, then all of them lie in $\Q_p$. Moreover, each $r_i$ lies in $\Z_p$ since $f_1$ is monic with integral coefficients. The discriminant of $f_1$ is
\[
 \prod_{i<j}(r_i-r_j)^2=\Delta_1=-31,
\]
which is a $p$-adic unit because $p \neq 31$, as $31$ ramifies in $E_1$. Thus the reduction of $f_1$ modulo $p$ has three distinct roots in $\F_p$. Now for any $a\equiv1\pmod p$, $f_a$ and $f_1$ have the same reduction,
and Hensel's lemma lifts each of these three simple roots to $\Z_p$. Hence $f_a$ splits over $\Q_p$, which means that $p$ splits completely in its splitting field $E_a$.

\medskip
Now fix a prime $q\in Q$. Each root of $f_a$ in $\F_q$ is a solution of $x^3-x^2=a$. Since $x\mapsto x^3-x^2$ sends both $0$ and $1$ to $0$, it takes at most $q-1$ different values in $\F_q$. Fix a missing value $b_q \in \F_q$ and choose $a\equiv b_q\pmod q$. Then the reduced polynomial $\overline{f_a}$ has no root in $\F_q$, so it is irreducible over $\F_q$. Since $\overline f_a$ is irreducible, hence separable, over $\F_q$, Hensel's lemma implies that $f_a$ has three distinct roots in the unramified cubic extension $F$ of $\Q_q$ and none in $\Q_q$. Hence every completion of $E_a$ above $q$ equals $F$, i.e., $q$ is unramified in $E_a$ with residue degree three.

\medskip
Finally, since $P$ and $Q$ are disjoint, the Chinese remainder theorem gives an integer $b$, unique modulo $m$, such that
\[
  b \equiv 1 \pmod{p}, \qquad
  b \equiv b_q \pmod{q} \qquad \text{for all } p \in P, \ q \in Q.
\]

Thus $(a)$ holds for every $a \equiv b \  (\textrm{mod} \ m)$, and there are at least $X/m-1$ such integers in $[1,X]$.

\bigskip
\noindent\emph{Step 2.}
It follows from the construction in Step 1 that each $f_a$ is irreducible over $\Q$, since it is irreducible over $\F_2$. Thus the
Galois group of the splitting field $E_a$ is either $A_3$ or $S_3$. If it were $A_3$, $\Delta_a$ would be a square in $\Q$
but $\Delta_a=-a(27a+4)<0$ for $a>0$. Hence the group is $S_3$ and the
fixed field of $A_3$ inside $E_a$ is $\Q(\sqrt{\Delta_a})$.

\medskip
Let $\mathcal A_0=\{a\in\Z:1\le a\le X,\ a\equiv b\pmod m\}$. It follows from Step 1 that for every prime dividing $m$, the reduction of
$f_a$ has distinct roots over an algebraic closure of the residue field. Consequently, no prime dividing $m$ divides $\Delta_a$. If $\ell^2 \mid \Delta_a$ for a prime $\ell$, then $\ell \nmid m$, so $\ell \geq 5$. As $\textrm{gcd}(a, 27a+4)$ divides $4$, it follows that $\ell^2$ divides $a$ or $27a+4$, in particular $\ell^2 \leq 27X+4$. As $27$ is invertible modulo $\ell^2$, the only forbidden classes are
\[
 a\equiv0\pmod{\ell^2}
 \qquad\text{or}\qquad
 a\equiv-4\cdot27^{-1}\pmod{\ell^2}.
\]

Now, by the Chinese remainder theorem, each of the above congruence conditions, combined with
$a\equiv b\pmod m$, gives one class modulo $m\ell^2$. Consecutive members
of this class are $m\ell^2$ apart, so at most $X/(m\ell^2)+1$ of them lie in $[1,X]$.

\medskip
Let $\mathcal A_1$ consist of the parameters in $\mathcal A_0$ with
squarefree discriminant. Since there are at most $\sqrt{27X+4}$ primes to consider, we get
\begin{align*}
 |\mathcal A_0\setminus \mathcal A_1|
 \le \sum_{\substack{\ell\le\sqrt{27X+4}\\ \ell\ \mathrm{prime},\ \ell\nmid m}}
       2\left(\frac{X}{m\ell^2}+1\right)
 &\le \frac{2X}{m}\sum_{k=5}^\infty\frac1{k^2}+2\sqrt{27X+4} \\
 &\leq \frac{X}{2m} + O(\sqrt{X}).
\end{align*}

Finally, since $|\mathcal{A}_0| \geq X/m -1$, subtracting the upper bound for the parameters discarded gives
\[
 |\mathcal A_1|\ge \frac{X}{3m}
\]
for all sufficiently large $X$, since $m$ is fixed.

\bigskip
\noindent\emph{Step 3.} Set $\mathcal A=\mathcal A_1$. For a fixed prime $\ell$, define
\[
 N_\ell(\mathcal A)=\#\{a\in\mathcal A:\ell\mid\Delta_a\}.
\]
As long as there is a prime $\ell$ with $0 < N_{\ell}(\mathcal{A}) < 2 \log X$, we remove from $\mathcal A$ all $a$ with $\ell \mid \Delta_a$. In this process, each prime is used at most once, so the process terminates and the remaining set satisfies (c), as well as (a) and (b). A small prime can divide many original discriminants, but it causes fewer
than $2\log X$ deletions when used. For a large prime we can do better
by counting how often it could have occurred in the first place.

\medskip
Fix $Y=X/\sqrt{\log X}$. Since $\log Y=\log X-\tfrac12\log\log X
\ge\tfrac12\log X$ for large $X$, the primes $\ell \leq Y$ remove at most
\[
 2\pi(Y)\log X\ll \frac{Y\log X}{\log Y}
 \ll \frac{X}{\sqrt{\log X}}
\]
parameters from $\mathcal{A}$, where the first estimate follows from Lemma \ref{lem:chebyshev}. For $\ell>Y$, divisibility by $\ell$ requires
$a\equiv0$ or $27a\equiv-4\pmod\ell$. Even among \emph{all} integers
in $[1,X]$ these two classes contain at most $2(X/\ell+1)$ candidates. Since no prime $\ell > 27X+4$ divides any $\Delta_a$ with $a \leq X$, the larger primes remove at most
\[
 2(X/Y+1)\pi(27X+4)
 \ll (\sqrt{\log X}+1)\frac{X}{\log X}
 \ll \frac{X}{\sqrt{\log X}}
\]
parameters. 

Since $m$ is fixed and both bounds are $o(X)$, for all
sufficiently large $X$, the total number of $a$'s removed in this step is at most
$X/(12m)$. Thus the remaining integers have cardinality at least
\[
 \frac{X}{3m}-\frac{X}{12m}=\frac{X}{4m}.
\]

This completes the proof of the lemma.\\
\end{proof}

We now assemble the fields $E_a$ obtained from the integers $a$ in the above lemma.\\

\begin{proposition}\label{cubic_pro}
   Let $P$ and $Q$ be as in Lemma \ref{cubic-selection}. For $X$ large, let $a_1,\dots,a_{s(X)}$ be the integers given by Lemma \ref{cubic-selection} and let $M=M_X$ be the compositum of $E_{a_1},\dots,E_{a_{s(X)}}$. Then $M/\Q$ is Galois, $A_3^{s(X)}\subseteq\Gal(M/\Q)\subseteq S_3^{s(X)}$ \textup{(}so $[M:\Q]\ge3^{cX}$\textup{)}, every $p\in P$ splits completely in $M$, every $q\in Q$ is unramified in $M$ with residue degree three and $\gamma(M/\Q)\to1$ as $X\to\infty$.
\end{proposition}

\begin{proof}
The local conditions at $P$ and $Q$ hold in $M$ because they hold in each $E_{a_i}$. It follows from Lemma \ref{cubic-selection} that $s(X) \geq cX$. Denote by $G$ the Galois group of $M/\Q$. Since the restriction map
\[
 G\longrightarrow
 \prod_{i=1}^{s(X)}\Gal(E_{a_i}/\Q)\simeq S_3^{s(X)}
\]
is injective, we can identify $G$ with a subgroup of $S_3^{s(X)}$. For $i\in\{1,\ldots,s(X)\}$, the restriction map
$G\to\Gal(E_{a_i}/\Q)$ is surjective, therefore we can choose
$\sigma=(\sigma_1,\ldots,\sigma_{s(X)})\in G$ such that
$\sigma_i$ is a three-cycle in $S_3$. Since the square of every permutation
is even, we have
\[
 w:= \sigma^2=(w_1,\ldots,w_{s(X)})\in G\cap A_3^{s(X)},
 \qquad w_i\ne 1.
\]

We now show that we can make any coordinate, other than
the $i$-th, trivial while keeping the $i$-th coordinate
nontrivial. Fix $j\ne i$. Let $K_i$ and $K_j$ be the quadratic fields in $E_{a_i}$ and $E_{a_j}$, respectively. Since $K_i$ and $K_j$ are distinct
quadratic extensions of $\Q$ (as $\Delta_{a_i} \neq \Delta_{a_j}$ are squarefree), we have
\[
 \Gal(K_iK_j/\Q)\simeq C_2\times C_2.
\]
Consequently, there exists an automorphism of $K_iK_j$
which fixes $K_i$ pointwise and acts nontrivially on
$K_j$. Let
$g=(g_1,\ldots,g_{s(X)})\in G$ be an extension of this automorphism to $M$.

Since $K_i$ and $K_j$ are the fixed fields of the
respective alternating subgroups, we obtain
\[
 g_i\in A_3
 \qquad\text{and}\qquad
 g_j\notin A_3.
\]

It follows that the element $w':=wgwg^{-1} \in G$ satisfies
\[
 w'_i=w_i(g_iw_ig_i^{-1})=w_i^2\ne1,
\]
while
\[
 w'_j=w_j(g_jw_jg_j^{-1})=w_jw_j^{-1}=1
\]
since conjugation by an odd permutation inverts every element of $A_3$. Moreover, if $w_k=1$ for some $k$, then $w'_k=1$.
Thus every coordinate that was already trivial remains
trivial under this operation. Repeating this procedure for each $j\ne i$, we obtain
an element of $G$ whose $i$th coordinate is a three-cycle
and whose remaining coordinates are trivial.
Consequently,
\[
 \{1\}^{i-1}\times A_3\times\{1\}^{s(X)-i}
 \subseteq G.
\]

Since $i$ was arbitrary, these subgroups together
generate $A_3^{s(X)}$. Therefore,
\[
 A_3^{s(X)}\subseteq G\subseteq S_3^{s(X)}.
\]
In particular,
\[
 [M:\Q]=|G|\ge |A_3^{s(X)}|=3^{s(X)}.
\]

Since $s(X) \geq cX$, it follows that $[M:\Q] \longrightarrow \infty$ as $X \longrightarrow \infty$.

\medskip
A ramified prime $q$ in $M$ is at least $5$ (as $2,3 \in Q$), so inertia is tame and cyclic by Lemma \ref{prop:tame-inertia}, as $|G|$ divides $6^{s(X)}$.
In each factor with $q\mid\Delta_a$, the quadratic subfield ramifies,
so the image of inertia is a cyclic subgroup of $S_3$ containing an odd permutation.
It must therefore be generated by a transposition.
In all other factors it is trivial, since $q \nmid \Delta_a$. Hence inertia in $M$ has order two.
Its generator $\tau_q$ is a transposition in at least $2\log X$ coordinates by Lemma \ref{cubic-selection}(c). In each such coordinate a three-cycle permutes the three transpositions transitively by conjugation. Since $A_3^{s(X)}\subseteq G$, we can conjugate independently
in each coordinate. Hence the conjugacy class
$C_q$ of $\tau_q$ in $G$ has size at least $3^{2\log X}$.

\medskip
By Lemma \ref{Checcoli-Fehm}, it suffices to
estimate Widmer's invariant over intermediate fields
$U=M^H$, where $H$ is a subgroup of $G$. Since inertia groups above $q$ are conjugate, the
proportion of primes above $q$ ramifying in $M/U$
is 
$$\frac{|H\cap C_q|}{|C_q|}.$$

Moreover, as the ramification
index is two, taking norms in
$q\mathcal O_M=\prod_{\mathfrak P\mid q}\mathfrak P^2$
gives
\[
 \sum_{\mathfrak P\mid q}\log N_{M/\Q}\mathfrak P
 =\frac{[M:\Q]}2\log q.
\]

\noindent
Thus, using Lemma \ref{lem:different}, the identity $N_{U/\Q}(d_{M/U})= N_{M/\Q}(\frak d_{M/U})$ and $[M:U]=|H|$, we get
\begin{align*}
 \frac{\log N_{U/\Q}(\mathfrak d_{M/U})}
 {[M:\Q][M:U]}
 &=\frac12\sum_{q\text{ ramified}}
 \frac{|H\cap C_q|}{|H|\,|C_q|}\log q\\
 &\le\frac12\sum_{q\text{ ramified}}
 \frac{\log q}{|C_q|}.
\end{align*}

\noindent
Since every ramified prime divides some
$\Delta_a=-a(27a+4)$ with $a\le X$, taking the supremum over subgroups $H$ of $G$ and applying
Lemma \ref{lem:chebyshev}, we obtain
\[
 0\le\log\gamma(M/\Q)
 \le\frac{\sum_{q\le27X+4}\log q}
 {2\cdot3^{2\log X}}
 \ll X^{1-2\log3}\longrightarrow0,
\]
where the sum runs over rational primes.
Consequently, $\gamma(M/\Q)\to1$ as $X\to\infty$.
\end{proof}

\section{Proof of Theorem \ref{Main 3}}
We construct the desired extension $L$ inductively as a tower of number fields, and then deduce Theorem 3 from Proposition \ref{cor'}.\\

Let $L_0=\Q$. Given a finite Galois extension $L_{n-1}$ of $\Q$, choose a prime $\ell_n$, different from $\ell_1,\dots,\ell_{n-1}$, that is unramified in $L_{n-1}$, and put $R_n=\{\ell_1,\dots,\ell_n\}$. Then we choose a finite set $P$ of primes $p>n+31$ with $p \notin R_n$ splitting completely in $D=L_{n-1}E_1$, such that
\[
\sum_{p\in P}\frac{\log p}{p+1}>2n+\log2.
\]
This is possible since, by the Chebotarev density theorem, the primes splitting completely in $D$ have Dirichlet density $1/[D:\Q]>0$, so the corresponding series diverges.

\medskip
Let $Y$ consist of the algebraic numbers of height at most $n$ whose minimal polynomial splits over $\Q_p$ for every $p\in P$. It follows from Theorem A that $Y$ is finite. Let $U$ be the Galois closure of $L_{n-1}(Y)$ and let $Q$ consist of the primes ramifying in $U$, the primes of $R_n$, together with all primes at most $n+3$.

\medskip
Every $p\in P$ splits completely in $U$ and $p \notin R_n$, so $P\cap Q=\emptyset$. The sets $P$ and $Q$ satisfy the hypotheses of Lemma \ref{cubic-selection}, so Proposition \ref{cubic_pro} provides a finite Galois extension $M_n/\Q$, a compositum of fields $E_a$, in which every $p\in P$ splits completely and every $q\in Q$ is unramified with residue degree three, and such that $[M_n:\Q]>n$ and $\log\gamma(M_n/\Q)<1/n$. Now define
\[
L_n=L_{n-1}M_n.
\]
The intersection $M_n\cap U$ is unramified at every finite prime, hence it equals $\Q$ by Minkowski's discriminant bound. Therefore $M_n$ and $U$ are linearly disjoint (as $M_n/\Q$ is Galois) and a $\Q$-basis of $M_n$ remains linearly independent over $U$. Let $\{1,\beta_2,\dots,\beta_d\}$ be a $\Q$-basis of $M_n$. If $\alpha\in L_n\cap U$, then, since $L_n=L_{n-1}M_n$, we can write
\[
\alpha=a_1+a_2\beta_2+\dots+a_d\beta_d,\qquad\text{where } a_i\in L_{n-1}.
\]
As $L_{n-1}\subseteq U$ and $\alpha\in U$, linear independence over $U$ implies that $\alpha=a_1\in L_{n-1}$. Hence
\[
L_n\cap U=L_{n-1}.
\]
Moreover, every prime in $P$ splits completely in $L_n$. Thus each $\alpha\in L_n$ with $h(\alpha)\le n$ belongs to $Y\subseteq U$ and hence to $L_{n-1}$.

\begin{proposition}\label{final}
The field $L=\bigcup_nL_n$ is an infinite Galois extension of $\Q$ contained in $\Q^{(3)}$, unramified at every prime of $R$, where $R=\{\ell_1, \ell_2, \ldots\}$, and it has property (N). Moreover, every Galois extension $\tilde L$ of $\Q$ containing $L$ satisfies the following.
\begin{enumerate}[(a)]
\item $\frak S(\tilde L)<\infty$
\item for every number field $K\subseteq\tilde L$, infinitely many number fields $M$ with $K\subseteq M\subseteq\tilde L$ satisfy $\gamma(M/K)\le e$
\item $\tilde L$ is nonabelian over every number field $K\subseteq\tilde L$.
\end{enumerate}
\end{proposition}

\begin{proof} The field $L$ is an infinite Galois extension of $\Q$ contained in $\Q^{(3)}$, since each $L_n$ is a compositum of splitting fields of cubic polynomials and $[L_n:\Q]\ge[M_n:\Q]>n$. Each $\ell_k$ is unramified in $L_{k-1}$ by its choice, and in $M_n$ for every $n\ge k$, since $\ell_k\in R_n\subseteq Q$ at stage $n$. By Lemma \ref{1'1}, $\ell_k$ is unramified in every $L_n$, and hence in $L$.

\medskip
For $T>0$, the repeated descent in the discussion above puts every element of $L$ of height at most $T$ in $L_{\lceil T\rceil-1}$. As $L_{\lceil T\rceil-1}$ is a number field, Northcott's theorem shows that $L(T)$ is finite. Hence $L$ has property (N). Now let $\tilde L$ be a Galois extension of $\Q$ containing $L$.

\medskip
\noindent
\textit{(a)} Note that every rational prime $p$ eventually belongs to the set $Q$ and at that stage $p$ has residue degree three in $M_n\subseteq\tilde L$. Therefore the residue degree of $p$ in $\tilde L$, when finite, is a multiple of three. Thus (2.2) gives
\[
\frak S(\tilde L)\le\sum_p\log p/(p^3+1)<\infty,
\]
and Theorem A does not apply to $\tilde L$.\\

\medskip
\noindent
\textit{(b)} Fix a number field $K\subseteq\tilde L$. The fields $F_n=KM_n\subseteq\tilde L$ satisfy $[F_n:K]=[M_n:M_n\cap K]\ge[M_n:\Q]/[K:\Q]$, so infinitely many of them are distinct. For every number field $F\supseteq K$ we have $F_nF=M_nF$. Restricting the supremum in (2.3) therefore gives
\[
1\le\gamma(F_n/K)\le\gamma(M_n/\Q)<e^{1/n},
\]
which tends to $1$ as $n$ tends to infinity. Hence infinitely many fields $M$ with $K\subseteq M\subseteq\tilde L$ satisfy $\gamma(M/K)\le e$, so the hypothesis of Theorem B fails for $\tilde L/K$.

\medskip
\noindent
\textit{(c)} Fix a number field $K\subseteq\tilde L$, and let $F$ be its Galois closure over $\Q$. Since $F/\Q$ is finite Galois, it has only finitely many subfields. Recall that $L$ is the compositum of extensions $M_n$, where $M_n$ is the compositum of fields $E_a$ obtained in Lemma \ref{cubic-selection} for suitable $X$. Taking $n$ large, we can choose $a$ such that $\Q(\sqrt{\Delta_a})\not\subseteq F$, since the fields $\Q(\sqrt{\Delta_a})$ occurring in $M_n$ are pairwise distinct and their number tends to infinity with $n$. Every nontrivial Galois subextension of $E_a/\Q$ contains $\Q(\sqrt{\Delta_a})$, because every proper normal subgroup of $S_3$ is contained in $A_3$. Hence $E_a\cap F=\Q$, and therefore $E_a\cap K=\Q$ and
\[
\Gal(KE_a/K)\cong\Gal(E_a/\Q)\cong S_3.
\]
Since $\tilde L/K$ is Galois and $KE_a\subseteq\tilde L$, restriction gives a surjection $\Gal(\tilde L/K)\twoheadrightarrow S_3$, hence $\tilde L/K$ is nonabelian.\\
\end{proof}

\begin{proof}[\bf Proof of Theorem 3]
Let $L$ and $R$ be as in Proposition \ref{final}, and put $L'=L(\zeta_3, \sqrt[3]{\ell} : \ell \in R)$. Since each field
\[
F_\ell=\Q(\zeta_3,\sqrt[3]\ell)\subseteq\Q^{(3)}
\]
is the splitting field of $x^3-\ell$, we have $L'\subseteq\Q^{(3)}$. Since no prime of $R$ ramifies in $L$, Proposition \ref{cor'} with $m=3$ and $A=R$ shows that $L'$ has property (N).

\medskip
Moreover, every $\ell\in R$ ramifies in $L'$, whereas, by Lemma \ref{1'1}, the field $LE$ is ramified at only finitely many primes of $R$ for every number field $E$, hence $[L':L]=\infty$. Together with Proposition \ref{final}, this proves \textit{(a)}.

\medskip
\noindent
For (b), let $\tilde L$ be a Galois extension of $\Q$ containing $L$. By Proposition \ref{final}\textit{(a)}, $\frak S(\tilde L)<\infty$, so Theorem A does not apply to $\tilde L$. By Proposition \ref{final}\textit{(b)}, the hypothesis of Theorem B fails for $\tilde L/K$ for every number field $K\subseteq\tilde L$. Finally, if $\tilde L\subseteq K^{(d)}_{\rm ab}$ for some number field $K$ and some $d$, then $\tilde LK/K$ is abelian, hence so is $\tilde L/(\tilde L\cap K)$, since $\Gal(\tilde LK/K)\cong\Gal(\tilde L/\tilde L\cap K)$. This contradicts Proposition \ref{final}\textit{(c)}, so \cite[Theorem 1]{BZ} does not apply to $\tilde L$ either.
\end{proof}

\section{Proof of Theorem \ref{Main4}}

Throughout this section, $K$ denotes a number field. Let $F=K^{(2)}$ and $G=\Gal(F/K)$. Then $G$ is an elementary abelian pro-$2$ group, and $\mu_3\subseteq F$, since $[K(\mu_3):K]\le2$. Let $V=F^\times/F^{\times3}$, written additively. For $x\in F^\times$ we write $[x]$ for its class in $V$. Thus $V$ is a vector space over $\mathbb{F}_3$, with $[x]+[y]=[xy]$ and $a[x]=[x^a]$ for $a\in\mathbb{Z}$, and $G$ acts $\mathbb{F}_3$-linearly on $V$ by $g[x]=[g(x)]$. As every element of $F^\times$ lies in a finite Galois extension $E/K$ contained in $F$, the stabilizer in $G$ of every element of $V$ contains an open subgroup $\Gal(F/E)$. For a continuous character $\chi\colon G\to\{\pm1\}$, let
$$V_\chi=\{v\in V: gv=\chi(g)v \text{ for all } g\in G\},$$ 

\noindent
which is a $G$-invariant $\mathbb{F}_3$-subspace of $V$. Since $\mu_3\subseteq F$, for every $g\in G$ there is a unique $\omega(g)\in\{\pm1\}$ such that $g(\zeta)=\zeta^{\omega(g)}$ for all $\zeta\in\mu_3$. This defines a continuous character $\omega$ of $G$, whose kernel is $\Gal(F/K(\mu_3))$.\\

It follows from Lemma~\ref{Kummer} with $n=3$ that the map $W\mapsto F(\sqrt[3]{W})$ is a bijection between the subgroups of $V$, that is, the $\mathbb{F}_3$-subspaces of $V$, and the abelian extensions of $F$ of exponent dividing $3$. Moreover, for every subspace $W\subseteq V$, the map $\sigma\mapsto\varphi_\sigma$ is an isomorphism $\Gal(F(\sqrt[3]{W})/F)\to\operatorname{Hom}(W,\mu_3)$, where $\varphi_\sigma(w)=\sigma(\sqrt[3]{w})/\sqrt[3]{w}$ are the Kummer coordinates of $\sigma$. We need the following lemma in order to prove Theorem~\ref{Main4}.\\

% Moreover, it satisfies 
% $$F(\sqrt[3]{W_1+W_2})=F(\sqrt[3]{W_1})F(\sqrt[3]{W_2}) \text{ and } F(\sqrt[3]{W_1\cap W_2})=F(\sqrt[3]{W_1})\cap F(\sqrt[3]{W_2}).$$ 

\begin{lemma}\label{lem:kummer8} Let $F, G, K$ and $V$ be as above. Then
\begin{enumerate}[\textup{(\alph*)}]
\item $V=\bigoplus_\chi V_\chi$, where $\chi$ runs over the continuous characters of $G$. Moreover, $W=\bigoplus_\chi(W\cap V_\chi)$ for every $G$-invariant subspace $W\subseteq V$.
\item Let $W\subseteq V$ be a $G$-invariant subspace. Then $F(\sqrt[3]{W})$ is Galois over $K$. Moreover, if $\sigma\in\Gal(F(\sqrt[3]{W})/F)$ and $g\in\Gal(F(\sqrt[3]{W})/K)$ restricts to $\bar g\in G$, then
\[
\varphi_{g\sigma g^{-1}}(w)=\varphi_\sigma(w)^{\omega(\bar g)\chi(\bar g)}\qquad\text{for all } w\in W\cap V_\chi.
\]
% \item $K^{(3)}=F(\sqrt[3]{V})$ and $K^{(3)}_{\mathrm{ab}}=F(\sqrt[3]{V_\omega})$.
\end{enumerate}
\end{lemma}

\begin{proof}
(a) Let $v\in V$, and choose a finite Galois extension $E/K$ contained in $F$ such that $v$ has a representative in $E$. Put $A=\Gal(E/K)$, a finite elementary abelian $2$-group. As $\Gal(F/E)$ fixes $v$, the element $gv$ only depends on the image $\bar g\in A$ of $g\in G$, and we write $\bar gv=gv$. For a character $\psi$ of $A$, put
\[
v_\psi=|A|^{-1}\sum_{a\in A}\psi(a)\,av\in V,
\]
which makes sense since $|A|$ is a power of $2$, hence invertible in $\mathbb{F}_3$. If $g\in G$ has image $b\in A$, then substituting $a\mapsto b^{-1}a$ gives $gv_\psi=|A|^{-1}\sum_{a\in A}\psi(a)\,(ba)v=\psi(b)v_\psi$. Hence $v_\psi\in V_\chi$, where $\chi$ is the composition of $G\to A$ with $\psi$. By Lemma~\ref{lem:characters},
\[
\sum_\psi v_\psi=|A|^{-1}\sum_{a\in A}\Bigl(\sum_\psi\psi(a)\Bigr)av=v .
\]
Thus $V=\sum_\chi V_\chi$. Moreover, each $v_\psi$ is a linear combination of the elements $av$, so it lies in every $G$-invariant subspace $W$ containing $v$, hence we also have $W=\sum_\chi(W\cap V_\chi)$. It remains to show that the sum is direct. Let $\chi_1,\dots,\chi_r$ be distinct characters of $G$ and let $v_i\in V_{\chi_i}$ with $v_1+\dots+v_r=0$. Let $E$ be the compositum of the fields $K_{\chi_i}$, so that all $\chi_i$ factor through $A=\Gal(E/K)$, and for $a\in A$ choose $g_a\in G$ with image $a$. For each $j$, the $\mathbb{F}_3$-linear map $u\mapsto|A|^{-1}\sum_{a\in A}\chi_j(a)g_au$ acts on $V_{\chi_i}$ as multiplication by $|A|^{-1}\sum_{a\in A}\chi_j(a)\chi_i(a)$. By Lemma~\ref{lem:characters} applied to the character $\chi_i\chi_j$ of $A$, this is $1$ if $i=j$ and $0$ otherwise. Applying this map to $v_1+\dots+v_r=0$ gives $v_j=0$.

\medskip
(b) Let $\tilde g$ be an automorphism of $\overline{\mathbb Q}$ fixing $K$, and let $g_0\in G$ be its restriction to $F$. Note that $\tilde g(F)=F$, as $F/K$ is Galois. If $x\in F^\times$ represents $w\in W$ and $y^3=x$, then $\tilde g(y)$ is a cube root of $\tilde g(x)$, which represents $g_0w\in W$. Hence 
$$\tilde g(F(\sqrt[3]{W}))\subseteq F(\sqrt[3]{W}),$$ and so $F(\sqrt[3]{W})/K$ is Galois. Now let $\sigma$, $g$ and $\bar g$ be as in the statement, let $w\in W\cap V_\chi$ be represented by $x\in F^\times$, and let $y^3=x$. Since $\chi(\bar g)=\chi(\bar g)^{-1}$, we have $\bar g^{-1}w=\chi(\bar g)w$, so $g^{-1}(x)=s^3x^{\chi(\bar g)}$ for some $s\in F^\times$. As $\mu_3\subseteq F$, it follows that $g^{-1}(y)=t\,y^{\chi(\bar g)}$ for some $t\in F^\times$. Since $\sigma$ fixes $F$, we get
\[
\sigma\bigl(g^{-1}(y)\bigr)=t\,\sigma(y)^{\chi(\bar g)}=\varphi_\sigma(w)^{\chi(\bar g)}\,g^{-1}(y).
\]
Applying $g$ and using $g(\zeta)=\zeta^{\omega(\bar g)}$ for $\zeta\in\mu_3$, we obtain $g\sigma g^{-1}(y)=\varphi_\sigma(w)^{\omega(\bar g)\chi(\bar g)}\,y$, as claimed.\\

\end{proof}

\begin{proposition}\label{lem:kummer8'} Let $F, K$ and $V$ be as above. Then $K^{(3)}=F(\sqrt[3]{V})$ and $K^{(3)}_{\mathrm{ab}}=F(\sqrt[3]{V_\omega})$.\\
\end{proposition}

\begin{proof}
Let $E$ be an extension of $K$ of degree at most $3$, and let $M$ be its Galois closure over $K$. If $[E:K]\le2$, then $E\subseteq F$. If $[E:K]=3$, then $\Gal(M/K)$ embeds into $S_3$ via its action on the three embeddings of $E$, and the fixed field $M_0$ of the intersection of $\Gal(M/K)$ with $A_3$ satisfies $[M_0:K]\le2$, so $M_0\subseteq F$. By Galois theory, $\Gal(MF/F)\simeq\Gal(M/M\cap F)$ is a subgroup of $\Gal(M/M_0)$, which is cyclic of order dividing $3$. Hence, by Lemma~\ref{Kummer}, $MF=F(\sqrt[3]{w})$ for some $w\in V$, and so $E\subseteq F(\sqrt[3]{w})$. Therefore $K^{(3)}\subseteq F(\sqrt[3]{V})$.\medskip

Conversely, by Lemma \ref{lem:kummer8}(a) and Lemma~\ref{Kummer}, it suffices to show that $F(\sqrt[3]{w})\subseteq K^{(3)}$ for every nonzero $w\in V_\chi$, where $\chi$ is a character of $G$. The line $\mathbb{F}_3w$ is $G$-invariant, so $F(\sqrt[3]{w})/K$ is Galois by Lemma \ref{lem:kummer8}(b). Let $\Gamma=\Gal(F(\sqrt[3]{w})/K)$ and $N=\Gal(F(\sqrt[3]{w})/F)$. Then $N\simeq\operatorname{Hom}(\mathbb{F}_3w,\mu_3)$ has order $3$, and $\Gamma/N\simeq G$ is a pro-$2$ group. By Lemmas~\ref{Sylow pro-p} and~\ref{lem:sylow-complement}, a Sylow pro-$2$ subgroup $P$ of $\Gamma$ satisfies $P\cap N=1$ and $PN=\Gamma$, so $P$ has index $3$ in $\Gamma$. By the Galois correspondence, the fixed field $E$ of $P$ is an extension of $K$ of degree $3$, and $EF$ is the fixed field of $P\cap N=1$, that is, $EF=F(\sqrt[3]{w})$. Hence $F(\sqrt[3]{w})=EF\subseteq K^{(3)}$.\medskip

For the second assertion, let $\Gamma=\Gal(F(\sqrt[3]{V_\omega})/K)$ and $N=\Gal(F(\sqrt[3]{V_\omega})/F)$. For $\sigma\in N$ and $g\in\Gamma$, Lemma \ref{lem:kummer8}(b) gives $\varphi_{g\sigma g^{-1}}(w)=\varphi_\sigma(w)^{\omega(\bar g)^2}=\varphi_\sigma(w)$ for all $w\in V_\omega$, so $g\sigma g^{-1}=\sigma$ by Lemma~\ref{Kummer}. Thus $N$ is central in $\Gamma$. As $N\simeq\operatorname{Hom}(V_\omega,\mu_3)$ is abelian of exponent $3$, it is a pro-$3$ group, and $\Gamma/N\simeq G$ is a pro-$2$ group. By Lemmas~\ref{Sylow pro-p} and~\ref{lem:sylow-complement}, there is a Sylow pro-$2$ subgroup $P\simeq G$ of $\Gamma$ with $P\cap N=1$ and $PN=\Gamma$. Since $N$ is central, the map $P\times N\to\Gamma$, $(x,y)\mapsto xy$, is an isomorphism, so $\Gamma$ is abelian. As $F(\sqrt[3]{V_\omega})\subseteq F(\sqrt[3]{V})=K^{(3)}$, we get $F(\sqrt[3]{V_\omega})\subseteq K^{(3)}_{\mathrm{ab}}$. Conversely, $K^{(3)}_{\mathrm{ab}}F$ is an abelian extension of $K$ contained in $F(\sqrt[3]{V})$, so $K^{(3)}_{\mathrm{ab}}F=F(\sqrt[3]{W})$ for a subspace $W\subseteq V$ by Lemma~\ref{Kummer}. This subspace is $G$-invariant, since $\tilde g(F(\sqrt[3]{w}))=F(\sqrt[3]{g_0w})$ in the notation of the proof of Lemma \ref{lem:kummer8}(b), and $F(\sqrt[3]{W})/K$ is Galois. Let $w\in W\cap V_\chi$ be nonzero. As $\Gal(F(\sqrt[3]{W})/K)$ is abelian, Lemma \ref{lem:kummer8}(b) gives $\varphi_\sigma(w)^{\omega(\bar g)\chi(\bar g)}=\varphi_\sigma(w)$ for all $\sigma\in\Gal(F(\sqrt[3]{W})/F)$ and $g\in\Gal(F(\sqrt[3]{W})/K)$. Choosing $\sigma$ with $\varphi_\sigma(w)\ne1$, which is possible by Lemma~\ref{Kummer}, and noting that every element of $G$ is the restriction of some $g$, we obtain $\chi=\omega$. By Lemma \ref{lem:kummer8}(a), $W$ is spanned by such eigenvectors, so $W\subseteq V_\omega$, and hence $K^{(3)}_{\mathrm{ab}}\subseteq F(\sqrt[3]{V_\omega})$.\\
\end{proof}

\begin{proof}[\bf Proof of Theorem \ref{Main4}] We divide the proof into two steps.

\medskip
\noindent
\textbf{Step 1. (Construction of $L$)}: Let $W=\bigoplus_{\chi\ne\omega}V_\chi$, so that $V=V_\omega\oplus W$ by Lemma \ref{lem:kummer8}(a). Taking the union of bases of the spaces $V_\chi$ with $\chi\ne\omega$, we obtain an $\mathbb{F}_3$-basis $(\gamma_n)_{n\in J}$ of $W$ consisting of eigenvectors, where $J=\{1,2,\dots\}$ if $W$ is infinite-dimensional and $J=\{1,\dots,\dim_{\mathbb{F}_3}W\}$ otherwise. For $n\in J$ we fix a representative $c_n\in F^\times$ of $\gamma_n$. Let $K_\omega=K(\mu_3)$ be the fixed field of $\ker\omega$; thus $K\subseteq K_\omega\subseteq F$ and $[K_\omega:K]\le2$.

\medskip
We choose inductively, for $n\in J$, elements $b_n\in K_\omega^\times$ and primes $q_n$ as follows, and we write $\beta_n=[b_n]$. Let $n\in J$, and suppose that $b_k$ and $q_k$ have been chosen for $k<n$. By the Chebotarev density theorem, infinitely many primes split completely in the Galois closure of $K_\omega$ over $\mathbb{Q}$. Moreover, for all but finitely many primes $q$, the elements $b_1,\dots,b_{n-1}$ and $c_1,\dots,c_n$ are units at every prime above $q$ of every number field containing them. Hence we can choose a prime $q_n>\max\{n,3\}$ that splits completely in the Galois closure of $K_\omega$ over $\mathbb{Q}$ such that $b_1,\dots,b_{n-1},c_1,\dots,c_n$ are units at all primes above $q_n$. In particular, $q_n$ is unramified in $K$.

If $\omega=1$, then $K_\omega=K$, and we put $b_n=q_n$. As $q_n$ splits completely in $K$, we have $v_{\mathfrak q}(b_n)=1$ for every prime $\mathfrak q$ of $K$ above $q_n$. If $\omega\ne1$, then $[K_\omega:K]=2$, and we let $s$ be the nontrivial element of $\Gal(K_\omega/K)$. As $q_n$ splits completely in $K_\omega$, every prime $\mathfrak q$ of $K$ above $q_n$ factors as $\mathfrak q\mathcal{O}_{K_\omega}=\mathfrak Q\cdot s(\mathfrak Q)$ with $\mathfrak Q\ne s(\mathfrak Q)$, and we fix such a $\mathfrak Q$ for every $\mathfrak q$. By the Chinese remainder theorem, there is $a\in\mathcal{O}_{K_\omega}$ with $a\equiv\pi_{\mathfrak Q}\pmod{\mathfrak Q^2}$ and $a\equiv1\pmod{s(\mathfrak Q)}$ for all these $\mathfrak Q$, where $\pi_{\mathfrak Q}\in\mathfrak Q\setminus\mathfrak Q^2$. Then $v_{\mathfrak Q}(a)=1$ and $v_{s(\mathfrak Q)}(a)=0$. We put $b_n=a/s(a)$. Since $v_{\mathfrak Q}(s(a))=v_{s(\mathfrak Q)}(a)$ and $v_{s(\mathfrak Q)}(s(a))=v_{\mathfrak Q}(a)$, we get $v_{\mathfrak Q}(b_n)=1$ and $v_{s(\mathfrak Q)}(b_n)=-1$.

In both cases, $b_n$ has valuation $\pm1$ at every prime of $K_\omega$ above $q_n$. Moreover, $\beta_n\in V_\omega$: an element $g\in G$ acts on $K_\omega$ trivially if $\omega(g)=1$ and as $s$ if $\omega(g)=-1$, and $s(b_n)=b_n^{-1}$, so $g(b_n)=b_n^{\omega(g)}$. Finally, let $E$ be a number field with $K_\omega\subseteq E\subseteq F$. Since $\Gal(F/K_\omega)$ is elementary abelian of exponent $2$, the extension $E/K_\omega$ is Galois of degree a power of $2$, so all its ramification indices are powers of $2$. As $v_{\mathfrak P}(b_n)=\pm e(\mathfrak P/\mathfrak P\cap K_\omega)$ for every prime $\mathfrak P$ of $E$ above $q_n$, we obtain
\begin{equation}\label{eq:val8}
v_\mathfrak{P}(b_n)\not\equiv0\pmod 3.
\end{equation}

\noindent
Now define $$z_n=\beta_n+\gamma_n, \quad U=\langle z_n:n\in J\rangle, \quad L_n=F(\sqrt[3]{z_1},\dots,\sqrt[3]{z_n}) \text{ and } L=\bigcup_nL_n=F(\sqrt[3]{U}).$$Here $n\in J$, $\sqrt[3]{z_n}$ denotes a cube root of $b_nc_n$, and $L_0=F$.
Since $\gamma_n=z_n-\beta_n$, we have $V_\omega+U\supseteq V_\omega+W=V$. If $\sum_na_nz_n\in V_\omega$ with $a_n\in\mathbb{F}_3$, almost all zero, then $\sum_na_n\gamma_n\in V_\omega\cap W=0$, so all $a_n$ vanish. Hence $V=V_\omega\oplus U$ and the elements $z_n$ are linearly independent, and Lemma~\ref{Kummer} together with Proposition \ref{lem:kummer8'} gives 
$$
K^{(3)}_{\mathrm{ab}}L=F(\sqrt[3]{V_\omega+U})=K^{(3)} \text{ and } K^{(3)}_{\mathrm{ab}}\cap L=F(\sqrt[3]{V_\omega\cap U})=F.
$$ Moreover, Lemma~\ref{Kummer} also implies that $[L_n:F]=3^n$, and hence $[L_n:L_{n-1}]=3$, for $n\in J$.

\medskip
It remains to show that $L$ has property (N).

\medskip
\noindent
\textbf{Step 2. ($L$ has property (N)): \quad} Let $n\in J$ and $\alpha\in L_n\setminus L_{n-1}$. The subspace $Y_n\subseteq V$ spanned by the $\beta_j$ and $\gamma_j$ with $j\le n$ is $G$-invariant, as it is spanned by eigenvectors. Hence $M_n=F(\sqrt[3]{Y_n})=F(\sqrt[3]{b_j},\sqrt[3]{c_j}:j\le n)$ is Galois over $K$ by Lemma~\ref{lem:kummer8}(b), and it contains $L_n$. Let $\widetilde E\subseteq M_n$ be the Galois closure over $K$ of $K(\mu_3,\alpha,\sqrt[3]{b_j},\sqrt[3]{c_j}:j\le n)$, and put $E=\widetilde E\cap F$. Then $E/K$ is a finite Galois extension with $K_\omega\subseteq E$ and $b_j,c_j\in E$ for $j\le n$. As $F\widetilde E=M_n$, restriction gives an isomorphism $\Gal(M_n/F)\to\Gal(\widetilde E/E)$, so by Lemma~\ref{Kummer} every element of $\Gal(\widetilde E/E)$ is determined by its action on the $\sqrt[3]{b_j}$ and $\sqrt[3]{c_j}$ with $j\le n$. In particular, the subgroup $Z$ of elements of $\Gal(\widetilde E/E)$ fixing $\sqrt[3]{b_j}$ for $j<n$ and $\sqrt[3]{c_j}$ for $j\le n$ embeds into $\mu_3$ via $\tau\mapsto\tau(\sqrt[3]{b_n})/\sqrt[3]{b_n}$.

Let $\mathfrak P$ be a prime of $\widetilde E$ above $\mathfrak q_n$, and let $I$ be its inertia group in $\widetilde E/E$. If $x$ is one of the elements $b_j$ with $j<n$ or $c_j$ with $j\le n$, then $x$ is a unit at $\mathfrak P\cap E$, which does not lie above $3$. So $\mathfrak P\cap E$ is unramified in $E(\sqrt[3]{x})$ by Lemma~\ref{lem:kummer-ram}(a), and $I$ fixes $\sqrt[3]{x}$ by Lemma~\ref{lem:inertia}(c). Thus $I\subseteq Z$. On the other hand, $\mathfrak P\cap E$ is totally ramified in $E(\sqrt[3]{b_n})$ by \eqref{eq:val8} and Lemma~\ref{lem:kummer-ram}(b), so $I$ moves $\sqrt[3]{b_n}$ by Lemma~\ref{lem:inertia}(c). Hence $I=Z$, and $Z$ has order $3$. As $\mathfrak P$ was arbitrary, Lemma~\ref{lem:inertia}(b) shows that $Z$ is contained in the inertia group in $\widetilde E/K$ of every prime of $\widetilde E$ above $\mathfrak q_n$. Moreover, since $q_n$ is unramified in $K$, the ramification index $e(\mathfrak P/q_n)=e(\mathfrak P/\mathfrak P\cap E)\,e(\mathfrak P\cap E/\mathfrak q_n)$ divides $6$. Indeed, $e(\mathfrak P/\mathfrak P\cap E)=|I|=3$ by Lemma~\ref{lem:inertia}(a), and the inertia group of $\mathfrak P\cap E$ in $E/K$ is cyclic by Lemma~\ref{prop:tame-inertia}, as $[E:K]$ is a power of $2$, and it has exponent dividing $2$.

Let $\tau$ be a generator of $Z$, and let $\sigma\in\Gal(M_n/F)$ restrict to $\tau$. Then $\varphi_\sigma(\beta_j)=\tau(\sqrt[3]{b_j})/\sqrt[3]{b_j}$ and $\varphi_\sigma(\gamma_j)=\tau(\sqrt[3]{c_j})/\sqrt[3]{c_j}$, so $\varphi_\sigma(z_j)=\varphi_\sigma(\beta_j)\varphi_\sigma(\gamma_j)$ is trivial for $j<n$ and nontrivial for $j=n$. Hence $\sigma$ fixes $L_{n-1}$ and restricts to a generator of $\Gal(L_n/L_{n-1})$, so that $\tau(\alpha)=\sigma(\alpha)\ne\alpha$. Moreover, for $\gamma\in\mathcal{O}_{\widetilde E}$ and a place $v$ of $\widetilde E$ corresponding to a prime $\mathfrak P$ above $\mathfrak q_n$, we have $\gamma-\tau\gamma\in\mathfrak P$, and so 
$$|\gamma-\tau\gamma|_v\le q_n^{-1/e(\mathfrak P/q_n)}\le q_n^{-1/6}.
$$
Applying Lemma~\ref{prop:inertia-estimate} to $\widetilde E/K$ and $\tau$, with $\mathfrak p=\mathfrak q_n$, $a=b=1$ and $\rho=1/6$, and using $[K_{\mathfrak q_n}:\mathbb{Q}_{q_n}]\ge1$, we obtain
\begin{equation}\label{eq:height8}
h(\alpha)\ \ge\ \frac12\left(\frac{\log q_n}{6[K:\mathbb{Q}]}-\log2\right).
\end{equation}

Now fix $T>0$ and choose $N$ such that the right-hand side of \eqref{eq:height8} exceeds $T$ for all $n>N$, which is possible as $q_n>n$. If $\alpha\in L$ has $h(\alpha)\le T$ and $n$ is minimal with $\alpha\in L_n$, then $n\le N$ by \eqref{eq:height8}. As $F$${}=K^{(2)}_{\mathrm{ab}}$ has property (N), the finitely many fields $L_n$ with $n\in J\cup\{0\}$ and $n\le N$ have property (N) by Lemma~\ref{1'2}. Thus $L(T)$ is finite.\\
\end{proof}

\section{Proof of Theorem \ref{Main5}}

We first recall a well known fact about abelian groups.\\

\begin{lemma}\label{lem:finexp}
Every infinite abelian group $A$ of finite exponent contains a subgroup isomorphic to $(\mathbb{Z}/p\mathbb{Z})^3$ for some prime $p$ dividing the exponent of $A$.
\end{lemma}

\begin{proof}
The group $A$ is the direct product of its $p$-primary components $A_p$, where $p$ runs over the finitely many primes dividing the exponent of $A$, so some $A_p$ is infinite. If $A_p[p]=\{x\in A_p:x^p=1\}$ were finite, then $A_p$ would be finite by induction on the exponent of $A_p$, since $x\mapsto x^p$ induces an isomorphism $A_p/A_p[p]\simeq A_p^p$ and $A_p^p[p]\subseteq A_p[p]$. Hence $A_p[p]$ is an infinite $\mathbb{F}_p$-vector space, and so it contains a subgroup isomorphic to $(\mathbb{Z}/p\mathbb{Z})^3$.\\
\end{proof}

The proof of Theorem~\ref{Main5} relies on the following lemma, which uses Proposition \ref{Topaz}.\\

\begin{lemma}\label{lem:abelian8}
Let $d\ge2$ and $D=d^2(d!)^3$. Then every abelian subgroup of $\Gal(K^{(D)}/K)$ has finite image in $\Gal(K^{(d)}/K)$.
\end{lemma}

\begin{proof}
Let $H$ be an abelian subgroup of $\Gal(K^{(D)}/K)$, and suppose that its image in $\Gal(K^{(d)}/K)$ is infinite. For every prime $p\le d$, we have $[K(\mu_{2p}):K]\le p\le d$, so $\mu_{2p}\subseteq K^{(d)}$. Replacing $H$ by its intersection with the open subgroup $\Gal(K^{(D)}/K(\mu_{2p}:p\le d))$, we may assume that $H$ fixes $\mu_{2p}$ for every prime $p\le d$. Since $\Gal(K^{(d)}/K)$ has exponent dividing $\operatorname{lcm}(1,\dots,d)$, the image of $H$ is an infinite abelian group of finite exponent, and hence it contains a subgroup $U\simeq(\mathbb{Z}/p\mathbb{Z})^3$ for some prime $p\le d$ by Lemma~\ref{lem:finexp}. 

\medskip
Since $K^{(d)}$ is the compositum of the Galois closures of the extensions of $K$ of degree at most $d$, and $U$ acts faithfully on $K^{(d)}$, we can choose three of these Galois closures $M_1,M_2,M_3$ one by one such that the subgroup of $U$ acting trivially on $M_1\cdots M_i$ has dimension at most $3-i$ over $\mathbb{F}_p$. Thus $U$ acts faithfully on $E=M_1M_2M_3(\mu_{2p})$. Then $[E:K]\le p\,(d!)^3$, as $[M_i:K]\le d!$ and $[K(\mu_{2p}):K]\le p$. Let $B\subseteq E$ be the fixed field of the image of $U$ in $\Gal(E/K)$. Then $\mu_{2p}\subseteq B$, as $U$ fixes $\mu_{2p}$, $\Gal(E/B)\simeq(\mathbb{Z}/p\mathbb{Z})^3$ and $[B:K]\le(d!)^3$. Let $H_B$ be the subgroup of elements of $H$ whose restriction to $E$ lies in $\Gal(E/B)$, so that $H_B$ fixes $B$ and maps onto $\Gal(E/B)$, as the image of $H$ in $\Gal(E/K)$ contains the image of $U$. Fix a primitive $p$-th root of unity $\zeta$.

\medskip
Every $p$-th root of an element $a\in B^\times$ has degree at most $p[B:K]\le D$ over $K$, and so it lies in $K^{(D)}$. Hence each $\sigma\in H_B$ defines a Kummer character $f_\sigma\in\operatorname{Hom}(B^\times,\mathbb{Z}/p\mathbb{Z})$, as defined after Lemma~\ref{Kummer}, and $X=\{f_\sigma:\sigma\in H_B\}$ is an $\mathbb{F}_p$-subspace of $\operatorname{Hom}(B^\times,\mathbb{Z}/p\mathbb{Z})$, as $\sigma\mapsto f_\sigma$ is a homomorphism. By Lemma~\ref{Kummer}, $E=B(\sqrt[p]{W_E})$ for a subgroup $W_E\subseteq B^\times/B^{\times p}$ of order $p^3$, and the Kummer coordinates of the restriction of $\sigma\in H_B$ to $E$ are $w\mapsto\zeta^{f_\sigma(w)}$. As $H_B$ maps onto $\Gal(E/B)\simeq\operatorname{Hom}(W_E,\mu_p)$, restriction to $W_E$ maps $X$ onto $\operatorname{Hom}(W_E,\mathbb{Z}/p\mathbb{Z})$, and so $\dim_{\mathbb{F}_p}X\ge3$.

\medskip
We claim that $f_\sigma(a)f_\tau(1-a)=f_\sigma(1-a)f_\tau(a)$ for all $\sigma,\tau\in H_B$ and $a\in B\setminus\{0,1\}$. First assume that $f_\sigma(a)=0$ and $k=f_\tau(a)\ne0$. Let $b$ be a $p$-th root of $a$ and, for $i\in\mathbb{Z}/p\mathbb{Z}$, let $z_i$ be a $p$-th root of $1-\zeta^ib$. These elements have degree at most $p^2[B:K]\le D$ over $K$, so they lie in $K^{(D)}$. As $\sigma$ fixes $b$ and $\zeta$, and $\tau(b)=\zeta^kb$, we have $\sigma(z_i)=c_iz_i$ and $\tau(z_i)=u_iz_{i+k}$ with $c_i,u_i\in\mu_p$. Comparing $\sigma\tau(z_i)=u_ic_{i+k}z_{i+k}$ with $\tau\sigma(z_i)=c_iu_iz_{i+k}$ gives $c_{i+k}=c_i$. Hence all $c_i$ are equal, as $k\ne0$ in $\mathbb{Z}/p\mathbb{Z}$, and $\sigma$ fixes the $p$-th root $\prod_iz_i$ of $\prod_i(1-\zeta^ib)=1-a$, i.e.\ $f_\sigma(1-a)=0$. In general, if $f_\tau(a)\ne0$, applying this to $\sigma'=\sigma^{f_\tau(a)}\tau^{-f_\sigma(a)}$, with integer exponents (so that $f_{\sigma'}=f_\tau(a)f_\sigma-f_\sigma(a)f_\tau$), which commutes with $\tau$ as $H$ is abelian and satisfies $f_{\sigma'}(a)=0$, we get $f_\tau(a)f_\sigma(1-a)-f_\sigma(a)f_\tau(1-a)=f_{\sigma'}(1-a)=0$. The case $f_\sigma(a)\ne0$ follows by symmetry, and the case $f_\sigma(a)=f_\tau(a)=0$ is trivial. Thus every pair of elements of $X$ satisfies this identity, and $\mu_{2p}\subseteq B$. As $B$ is a number field, Proposition \ref{Topaz} (see remark after it), applied to the $\mathbb{F}_p$-subspace $X$, gives $\dim_{\mathbb{F}_p}X\le2$, a contradiction.\\
\end{proof}

\begin{proof}[\bf Proof of Theorem \ref{Main5}]
If (a) holds, we may take $L_d=K^{(d)}$. For the converse, it suffices to prove the last assertion, which we then apply with $L=L_D$. Replacing $L$ by $KL$, which has property (N) by Lemma \ref{1'2} since $KL/L$ is finite, we may assume $K\subseteq L$. Since $K^{(D)}=K^{(D)}_{\mathrm{ab}}L$, the restriction map embeds $H=\Gal(K^{(D)}/L)$ into $\Gal(K^{(D)}_{\mathrm{ab}}/K)$, so $H$ is abelian. By Lemma \ref{lem:abelian8}, its image $\Gal(K^{(d)}/K^{(d)}\cap L)$ in $\Gal(K^{(d)}/K)$ is finite. Hence $K^{(d)}$ is a finite extension of $K^{(d)}\cap L$, which has property (N) as a subfield of $L$. Thus $K^{(d)}$ has property (N) by Lemma \ref{1'2}.
\end{proof}

\end{document}